\documentclass[12pt]{article}  

\usepackage[
    letterpaper,
    textwidth=6.5in,   
    textheight=9.0in,  
    centering          
]{geometry}

\usepackage{amsmath} 
\usepackage{amssymb}  
\usepackage{amsthm}
\usepackage{graphicx}
\usepackage{xcolor}
\usepackage[nodisplayskipstretch]{setspace}
\usepackage{caption}
\usepackage{subcaption}
\usepackage{tablefootnote}
\usepackage{cite}
\usepackage{url}
\newcommand{\m}[1]{{\bf{#1}}}

\newcommand{\bb}[1]{\mathbb #1}
\newcommand{\C}[1]{{\cal {#1}}}

\newtheorem{proposition}{Proposition}

\title{\LARGE \bf
Method for Solving Singular Optimal \\ Control Problems via Costate \\ Augmentation and Direct Collocation}

\author{Arin M. Crow\thanks{Ph.D.~Candidate, Department of Mechanical and Aerospace Engineering, University of Florida, Gainesville, FL 32611, USA. Email: arincrow@ufl.edu.} ~and Anil V. Rao\thanks{Professor, Department of Mechanical and Aerospace Engineering, University of Florida, Gainesville, FL 32611, USA. Email: anilvrao@ufl.edu.} 
}
\date{\vspace{-5ex}} 

\begin{document}
\onecolumn

\maketitle
\thispagestyle{empty}

\begin{abstract} 
A direct collocation method is presented for solving singular optimal control problems in which the singular control and/or singular arc entrance conditions depend upon the costate. The method employs a multiple-phase formulation in which the singular arc entrance conditions are enforced explicitly and the appropriate higher-order derivative of the switching function is enforced as a path constraint. The singular control is retained as an optimization variable, and
the costate dynamics are augmented to the state dynamics only in singular phases where the singular control and/or singular arc entrance conditions depend upon the costate. The method does not require either algebraic simplification of the singular arc conditions or solution of the Hamiltonian dynamics over the entire problem horizon. Conditions are established under which the costate-augmented formulation preserves global optimality of the original optimal control problem. The resulting multiple-phase optimal control problem is discretized using integral Legendre-Gauss-Lobatto (LGL-I) collocation. The method is demonstrated on three benchmark problems and is compared against three alternative numerical methods for solving singular optimal control problems. In addition, the costate obtained via costate augmentation is compared with the costate approximation obtained via transformation of the Lagrange multipliers associated with the state collocation constraints. The numerical results demonstrate that the method accurately approximates the singular control and the locations of control discontinuities without requiring regularization.

\end{abstract}

\doublespacing

\section{Introduction}
The goal of an optimal control problem is to determine the state and/or control of a controlled dynamical system that optimizes a specified performance index while satisfying dynamic constraints, path constraints, and boundary conditions. Many optimal control problems do not have an analytic solution, and therefore must be solved numerically. Numerical methods for solving optimal control problems are typically categorized as either indirect methods or direct methods. In an indirect method, the first-order optimality conditions are derived, and the optimal control problem is converted into a Hamiltonian boundary value problem (HBVP). In a direct method, the state and/or control are parameterized, and the optimal control problem is transcribed into a finite-dimensional nonlinear programming problem (NLP) which can be solved using established solvers such as \textit{IPOPT} \cite{BieglerZavala2009}, \textit{SNOPT} \cite{GillMurray2002}, or \textit{KNITRO} \cite{Byrd2006}.

A particular class of direct methods that has become increasingly popular is the class of {\em Gaussian quadrature orthogonal collocation methods} \cite{BensonRao2006,GargRao2010,GargRao2011,GargRao2009}. The most common sets of support points include Legendre-Gauss (LG) points \cite{BensonRao2006,RaoBenson2010}, Legendre-Gauss-Radau (LGR) points \cite{GargRao2010,GargRao2011,GargRao2009,Kameswaran2008}, and Legendre-Gauss-Lobatto (LGL) points \cite{Elnagar1995,FahrooRoss2001,FahrooRoss2008,Gong2008,Garrido2023,AbadiaDoyleRao2026}.  These methods approximate the state using a basis of Lagrange polynomials, and the dynamics are collocated at the Gauss quadrature points associated with the particular method (LG, LGR, or LGL).  

While Gaussian quadrature collocation methods are well suited for approximating the solution of optimal control problems whose solutions are smooth, many optimal control problems have solutions where the control is not smooth. Such nonsmoothness in the control most commonly arises when the optimal control is bang-bang and/or singular.  The case of singular optimal control problems is particularly challenging because a singular arc is one where Pontryagin's Minimum Principle fails to yield a complete solution.  Moreover, higher-order optimality conditions must be derived in order to obtain the singular control.  Solving optimal control problems with nonsmooth solutions presents several challenges. First, accurately approximating the locations of control discontinuities is often difficult. Second, accurately determining the singular control can be challenging because the necessary higher-order optimality conditions must be enforced. Third, when the original optimal control problem is approximated using a direct collocation method, the costate dynamics are not part of the resulting NLP.

Many applications give rise to singular optimal control problems where the singular control depends explicitly upon the costate.  Consequently, it is insufficient to transcribe the original optimal control problem to an NLP using direct collocation because the approximation of the costate dynamics is not included in this NLP. Instead, if either the singular control or the singular arc conditions depend upon the costate, a standard direct collocation method must be modified to somehow include the approximation of the costate dynamics.

The aforementioned challenges have led to the development of several regularization methods for solving singular optimal control problems.  In a regularization method, the original optimal control problem is made more computationally tractable via the inclusion of a regularization parameter. A sequence of regularized problems are then solved by varying the value of the regularization parameter with the goal of approaching the singular control. Examples of regularization methods for singular optimal control include an approach that combines direct and indirect transcription methods to regularize singular segments while employing a standard direct collocation method in nonsingular segments~\cite{AndrsMartnez2018}, a quadratic regularization method~\cite{PagerRao2022}, and a total variation regularization approach~\cite{AtkinsAghaeeHager2020}.  

In addition to regularization methods, several alternative approaches have been proposed for solving singular optimal control problems without regularization. First, Ref.~\cite{ChenBiegler2016} employs a mesh refinement strategy with a moving finite element technique to approximate the singular control. Second, Ref.~\cite{AndrsMartnez2020} employs an indirect moving finite element strategy to approximate the singular control. Third, Ref.~\cite{Bonnans2013} presents an indirect shooting approach for singular optimal control problems where the singular control is expressed as a function of the state and costate, and the resulting shooting equations are parameterized by the initial costate and switching time. Fourth, Ref.~\cite{KimChaPeng2011} develops a control algorithm based on Pontryagin's Minimum Principle (PMP) for hybrid electric vehicles, where assumptions about the battery dynamics allow the costate to be treated as constant. Finally, Ref.~\cite{CrowRao2026} develops a multiple-phase Integral Legendre-Gauss-Lobatto (LGL-I) collocation method that aids in locating control discontinuities but does not address problems where the singular control and/or the singular arc conditions depend explicitly on the costate.

It is noted that Ref.~\cite{Aghaee2021} also presents a method for solving singular optimal control problems in which the singular control depends upon the costate. The method of Ref.~\cite{Aghaee2021} reformulates the optimal control problem as an optimization problem in which the switch times and the initial value of the costate are optimization variables. The Hamiltonian dynamics are integrated forward in time over the entire problem horizon, and the control is obtained as a function of the state, costate, and time in order to evaluate the Hamiltonian vector field. In contrast, the method of this paper retains the singular control as an optimization variable and determines the state, control, and costate simultaneously by enforcing explicitly both the singular arc entrance conditions and the appropriate higher-order derivative of the switching function as a path constraint. Furthermore, the Hamiltonian dynamics are included only in those singular phases where the singular control and/or singular arc entrance conditions depend upon the costate, thereby reducing the dimension of the dynamical system outside these phases. Moreover, an approximation to the costate over the entire problem horizon can still be obtained via transformation of the Lagrange multipliers associated with the state collocation constraints as described in Ref.~\cite{AbadiaDoyleRao2026}. Finally, the method of this paper does not require algebraic simplification of the singular arc conditions, thereby providing a formulation that is amenable to algorithmic differentiation.

This paper presents a direct multiple-phase method for solving singular optimal control problems in which the singular control and/or singular arc entrance conditions may depend upon the costate.  With a priori knowledge of the control switching structure, the method of this paper augments the costate dynamics to those phases where the singular control and/or the singular arc conditions depend explicitly on the costate.  This multiple-phase formulation isolates the singular and bang-bang segments, and the switch times are included as optimization variables. As a result, the higher-order optimality conditions can be enforced explicitly while still allowing a direct collocation method to be employed. 

The contributions of this research are as follows. First, a
costate-dependent direct collocation method is developed for solving
singular optimal control problems. In contrast to regularization methods
such as those described in Refs.~\cite{PagerRao2022,AtkinsAghaeeHager2020},
the method enforces the singular arc conditions explicitly. Second,
the method does not require either an explicit expression for the
singular control or an algebraic elimination of the costate from the
singular arc conditions. Instead, the derivatives of the switching
function can be used without simplification as constraints in the
optimal control problem.  Third, because costate augmentation is performed only in those singular phases where the singular control and/or singular arc entrance
conditions depend upon the costate, it is not necessary to include the
costate dynamics over the entire problem horizon. This last feature is
particularly important because the potentially unstable Hamiltonian
dynamics \cite{RaoMease1999,RaoMease2000} must be solved only within the costate-dependent singular intervals. Fourth, conditions are established under which the costate-augmented formulation preserves global optimality of the original optimal
control problem. Finally, the numerical results demonstrate that the method can provide substantially more accurate approximations of the singular
control than existing regularization methods while eliminating the need
to select a regularization parameter.

The remainder of this paper is organized as follows. Section \ref{sec:Bolza} introduces the Bolza optimal control problem in continuous time. Section \ref{sec:multiphase} describes the multiple-phase formulation of the Bolza optimal control problem. Section \ref{sec:costateAug} describes the costate augmentation method for solving singular optimal control problems that depend on the costate. Section \ref{sec:LGLI} describes the multiple-phase LGL-I collocation method used to transcribe the Bolza optimal control problem into an NLP. 
Section \ref{sec:example} applies the costate augmentation method to three benchmark problems in which the performance of the presented method is compared against three other methods. Section \ref{sec:summary-of-results} provides a brief summary of the numerical results obtained in Section \ref{sec:example}. Finally, Section \ref{sec:conclusions} provides conclusions on this research.

\section{Bolza Optimal Control Problem} \label{sec:Bolza}
Consider the following optimal control problem in Bolza form in terms of the elapsed time, $t$, where $t\in [t_0,t_f]$. Determine the state, $\mathbf{x}(t) \in \mathbb{R}^{n_x}$, and the control, $\mathbf{u}(t) \in \mathbb{R}^{n_u}$, that minimizes the objective functional
\begin{equation} \label{eqn:BolzaObjt}
    \mathcal{J} = \mathcal{M}(\mathbf{x}(t_0),t_0,\mathbf{x}(t_f),t_f)+\int_{t_0}^{t_f}{\mathcal{L}(\mathbf{x}(t),\mathbf{u}(t),t)\mathrm{d}t,}
\end{equation}
subject to the dynamic constraints
\begin{equation}\label{eqn:BolzaDynt}
    \frac{\mathrm{d}\mathbf{x}(t)}{\mathrm{d}t} \equiv \dot{\mathbf{x}}(t) = \mathbf{f}(\mathbf{x}(t),\mathbf{u}(t),t) ,
\end{equation}
the boundary conditions
\begin{equation}\label{eqn:BolzaBCt}
    \mathbf{b}_{\min} \leq \mathbf{b}(\mathbf{x}(t_0), t_0, \mathbf{x}(t_f), t_f)\leq \mathbf{b}_{\max},
\end{equation}
and the control inequality constraints
\begin{equation}\label{eqn:BolzaPCt}
    \mathbf{u}_{\min} \leq \mathbf{u}(t) \leq \mathbf{u}_{\max}, 
\end{equation}
where $n_x$ is the number of state variables and $n_u$ is the number of control variables. The functions $\C{M}$, $\C{L}$, $\m{f}$, and $\m{b}$ are defined by the following mappings:
\begin{equation}
    \begin{aligned}
        \C{M} & : & \bb{R}^{n_x} &\times \bb{R} \times \bb{R}^{n_x} \times \bb{R} & \rightarrow &\quad \bb{R},\\
        \C{L} & : & \bb{R}^{n_x} &\times \bb{R}^{n_u}  \times \bb{R} & \rightarrow & \quad\bb{R},\\
        \m{f} & : & \bb{R}^{n_x} &\times \bb{R}^{n_u}  \times \bb{R} & \rightarrow & \quad\bb{R}^{n_x},\\
        \m{b} & : & \bb{R}^{n_x} &\times \bb{R} \times \bb{R}^{n_x}  \times \bb{R} & \rightarrow & \quad\bb{R}^{n_b},\\
    \end{aligned}
\end{equation}
where $n_b$ is the number of boundary conditions.

\section{Multiple-Phase Bolza Optimal Control Problem} \label{sec:multiphase}
This section presents a multiple-phase formulation of the Bolza optimal control problem. In many applications, optimal trajectories exhibit nonsmooth control structures that are more naturally represented using a multiple-phase formulation. To address this need, a general multiple-phase framework is developed that introduces state phase continuity conditions to enable the accurate treatment of switching behavior in optimal control problems with nonsmooth solutions.

\begin{figure}[ht]
    \centering
    \includegraphics[width=.7\linewidth]{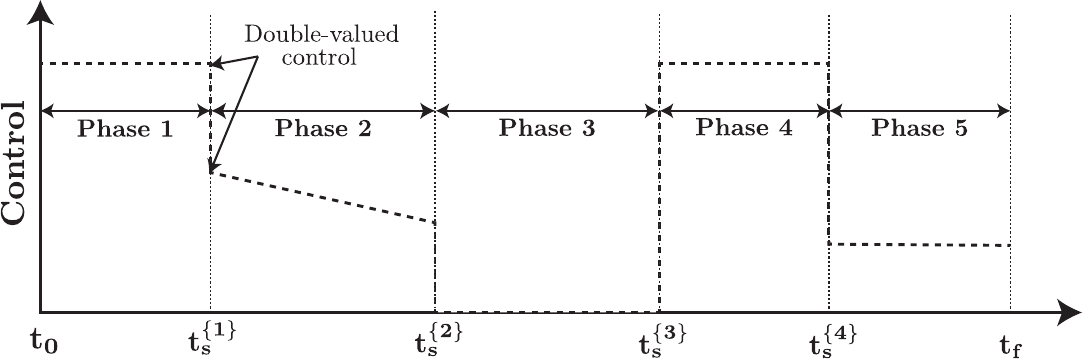}
    \caption{Schematic of a multiple-phase optimal control problem.}
    \label{fig:multPhaseDiag}
\end{figure}

The approach partitions the time horizon $t \in [t_0,t_f]$ of the Bolza optimal control problem into $P$ phases. Let $\mathcal{P} = \{1,\ldots,P\}$ be the set of phase indices. The $p^{th}$ phase is defined as $\mathcal{P}_p= \Big[t_s^{\{p-1\}},t_s^{\{p\}}\Big],p \in \mathcal{P}$. The phases have the following properties
\begin{equation}
    \begin{aligned}
        \bigcup^P_{q=1}\mathcal{P}_q &= [t_0,t_f],&  \bigcap^{p+1}_{q=p} \mathcal{P}_q&= \{t_s^{\{p\}}\},
    \end{aligned}
\end{equation}
where $t_s^{\{p\}}, ~p = 1,\ldots,P-1$ are the phase interface variables (or switch times), $t_s^{\{0\}}=t_0$, and $t_s^{\{P\}}=t_f$. Figure \ref{fig:multPhaseDiag} depicts the multiple-phase control structure along with the resulting double-valued control allowed at each phase interface.

Let $\mathbf{x}^{\{p\}}(t)$ and $\mathbf{u}^{\{p\}}(t)$ denote the state and control, respectively, in phase $\mathcal{P}_p, ~ p \in \mathcal{P}$. Continuity in the state between adjacent phases $\mathcal{P}_{p}$ and $~\mathcal{P}_{p+1}$ is then enforced with the condition 
\begin{equation} \label{eqn:multBolzaCont}
    \mathbf{x}^{\{p\}}(t_s^{\{p\}}) = \mathbf{x}^{\{p+1\}}(t_s^{\{p\}}), \quad p = 1,\ldots,P-1.
\end{equation}
The multiple-phase Bolza optimal control problem in elapsed time, $t$, where $t \in [t_s^{\{p-1\}},t_s^{\{p\}}], ~ p \in \mathcal{P}$ can be written as follows: minimize the objective functional
\begin{equation} \label{eqn:multBolzaObjt}
    \mathcal{J} = \mathcal{M}(\mathbf{x}^{\{1\}}(t_0),t_0,\mathbf{x}^{\{P\}}(t_f),t_f)+\sum_{p=1}^P\int_{t_s^{\{p-1\}}}^{t_s^{\{p\}}}{\mathcal{L}(\mathbf{x}^{\{p\}}(t),\mathbf{u}^{\{p\}}(t),t)\mathrm{d}t,}
\end{equation}
subject to the dynamic constraints
\begin{equation}\label{eqn:multBolzaDynt}
    \dot{\mathbf{x}}^{\{p\}}(t) = \mathbf{f}(\mathbf{x}^{\{p\}}(t),\mathbf{u}^{\{p\}}(t),t), \quad p \in \mathcal{P},
\end{equation}
the boundary conditions
\begin{equation}\label{eqn:multBolzaBCt}
    \mathbf{b}_{\min} \leq \mathbf{b}(\mathbf{x}^{\{1\}}(t_0), t_0, \mathbf{x}^{\{P\}}(t_f), t_f)\leq \mathbf{b}_{\max},
\end{equation}
the control inequality constraints
\begin{equation}\label{eqn:multBolzaPCt}
\mathbf{u}_{\min} \leq \mathbf{u}^{\{p\}}(t) \leq \mathbf{u}_{\max}, \quad p \in \mathcal{P},
\end{equation}
and the state phase continuity conditions as seen in Eq.~\eqref{eqn:multBolzaCont}.

\section{Costate Augmentation Method} \label{sec:costateAug}

This section provides a description of the costate augmentation method that forms the basis of the method developed in this paper.  In particular, the method of this paper employs a multiple-phase formulation that partitions the time horizon into regular, bang-bang, and singular phases. The dynamics and constraints in a particular phase depend on the structure of the control in that phase.  In a phase where the control is either regular, bang-bang, or the singular arc conditions do {\em not} depend upon the costate, the dynamics are described by only the original state dynamics. On the other hand, in a singular phase where the singular arc conditions {\em do} depend upon the costate, the complete dynamics in that phase include both the state and costate dynamics.  The remainder of this section provides a derivation of the costate-dependent multiple-phase formulation of the original optimal control problem.  

\subsection{First-Order Optimality Conditions}\label{sect:first-order-optimality}

To gain an understanding as to how the original optimal control problem is partitioned into multiple phases and the role that the costate plays in this multiple-phase formulation, consider the first-order optimality conditions of the original optimal control problem.  The state and costate dynamics arising from the first-order optimality conditions \cite{Kirk2004} are given as 
\begin{eqnarray}\label{eqn:BolzaStateDyn}
    \dot{\mathbf{x}}^\top(t) & = & \phantom{-}\frac{\partial \mathcal{H}}{\partial \boldsymbol{\lambda}} = \mathcal{H}_{\boldsymbol{\lambda}} = \mathbf{f}^\top\left(\mathbf{x}(t),\mathbf{u}(t),t\right), \\
\label{eqn:BolzaCostateDyn}
    \dot{\boldsymbol{\lambda}}^\top(t) & = & -\frac{\partial \mathcal{H}}{\partial \mathbf{x}} = -\mathcal{H}_{\mathbf{x}} = \mathbf{q}^\top\left(\mathbf{x}(t),\boldsymbol{\lambda}(t),\mathbf{u}(t),t\right), 
\end{eqnarray}
where
\begin{equation}\label{eqn:BolzaHam}
    \mathcal{H}(\m{x}(t),\m{u}(t),\boldsymbol{\lambda}(t),t) = \mathcal{L}(\m{x}(t),\m{u}(t),t) + \boldsymbol{\lambda}^\top\mathbf{f}(\m{x}(t),\m{u}(t),t)
\end{equation} 
is the Hamiltonian and $\boldsymbol{\lambda}(t) \in \mathbb{R}^{n_x}$ is the costate. Together, Eqs.~\eqref{eqn:BolzaStateDyn}~and~\eqref{eqn:BolzaCostateDyn} form a Hamiltonian system. When the optimal control lies in the interior of the admissible control set and is regular, the control can be determined from the weak form of Pontryagin's Minimum Principle (PMP) \cite{Kirk2004}, that is, 
\begin{equation}\label{eqn:weakPMP}
    \frac{\partial \mathcal{H}}{\partial \mathbf{u}} = \mathcal{H}_{\mathbf{u}} =\mathbf{0}.
\end{equation}
On the other hand, when the control lies on the boundary of the admissible control set, the optimal control is obtained using the strong form of PMP \cite{Pontryagin1962}, that is,
\begin{equation}\label{eqn:strongPMP}
    \m{u}^*(t) = \arg\min_{\m{u}\in\C{U}} \mathcal{H}(\mathbf{x}^*(t),\mathbf{u}(t),\boldsymbol{\lambda}^*(t),t),
\end{equation}
where
\[
\C{U}=\left\{\mathbf{u}\in\mathbb{R}^{n_u}:\mathbf{u}_{\min}\leq\mathbf{u}\leq\mathbf{u}_{\max}\right\}
\]
defines the admissible control set.  An optimal control is defined as singular if neither the weak nor the strong form of PMP yields a complete solution. In the case of a singular control, higher-order optimality conditions must be derived and solved. 

\subsection{Singular Arc Conditions}\label{sect:singular-arc-conditions}

Suppose now that the optimality conditions are further specialized to the case where the control is either bang-bang or singular.  To this end, consider the case where the state dynamics are a linear function of a single scalar control.  Then Eq.~\eqref{eqn:BolzaDynt} can be written as
\begin{equation}
    \mathbf{\dot{x}}(t) = \mathbf{f}(\mathbf{x}(t),u(t),t) = \mathbf{h}(\mathbf{x}(t),t)+\mathbf{g}(\mathbf{x}(t),t)u(t),
\end{equation}
where $\mathbf{h}$ and $\mathbf{g}$ do not depend on the control. Assume further that the Lagrange cost is affine in a scalar control such that
\begin{equation}
    \mathcal{L}(\m{x}(t),u(t),t) = \mathcal{L}_0(\mathbf{x}(t),t)+\ell(\mathbf{x}(t),t)u(t).
\end{equation}
Consequently, the Hamiltonian from Eq. \eqref{eqn:BolzaHam} is affine in the control and can be rewritten as
\begin{equation}\label{eqn:Hamiltonian-linear-in-control}
    \mathcal{H}(\mathbf{x}(t),u(t),\boldsymbol{\lambda}(t),t) = \mathcal{L}_0(\mathbf{x}(t),t) + \boldsymbol{\lambda}^\top(t)\mathbf{h}(\mathbf{x}(t),t) + [\ell(\m{x}(t),t) + \boldsymbol{\lambda}^\top(t)\mathbf{g}(\mathbf{x}(t),t)] u(t),
\end{equation}
where  $\phi(\m{x}(t),\boldsymbol{\lambda}(t),t) = \partial \mathcal{H}/\partial u = \ell(\m{x}(t),t) + \boldsymbol{\lambda}^\top(t)\mathbf{g}(\m{x}(t),t) $ is the {\em switching function}. The sign and value of the switching function determine if the control is bang-bang or singular. In particular, using the strong form of PMP, the optimal control associated with the Hamiltonian in Eq.~\eqref{eqn:Hamiltonian-linear-in-control} is given as
\begin{equation}
    u^*(t) = \arg \min_{u\in [u_{\min},u_{\max}]}\mathcal{H}(\mathbf{x}^*(t),u(t),\boldsymbol{\lambda}^*(t),t)  
    = \begin{cases}
        u_{\min}, & \phi(\mathbf{x}(t), \boldsymbol{\lambda}(t),t) > 0,\\
        u_s, & \phi(\mathbf{x}(t), \boldsymbol{\lambda}(t),t) = 0, \; t\in\textrm{nonzero interval},\\
        u_{\max}, & \phi(\mathbf{x}(t), \boldsymbol{\lambda}(t),t) < 0.\\
    \end{cases}
\end{equation}
The control is bang-bang if $u^*$ is either $u_{\min}$ or $u_{\max}$.  On the other hand, if the switching function is zero over a nonzero interval $[t_1,t_2]$, the control lies on a singular arc. In this case, the strong form of PMP does not uniquely determine the control, and higher-order optimality conditions must be derived to obtain a complete solution. 

Because the weak form of PMP, as given in Eq.~\eqref{eqn:weakPMP}, fails to yield the control when the control is singular, additional optimality conditions must be derived.  Included in these additional conditions are derivatives of the switching function.  In particular, the switching function must be differentiated until the control appears \cite{Schattler2012}.  Now, because a singular control requires the switching function to vanish over the singular phase $t\in[t_s^{\{p-1\}},t_s^{\{p\}}]$, all higher time derivatives of the switching function must also vanish on that same time interval. The optimal control, $u^*$, can be solved by the condition
\begin{equation}\label{eqn:diffCon}
    \psi(\m{z}(t),u^*(t),t) = \frac{\mathrm{d}^{(2r)}}{\mathrm{d}t^{(2r)}} \phi = 0, \quad r = 1,2,\ldots,
\end{equation}
where $2r$ is the minimum number of derivatives of $\phi$ required for the control to appear explicitly, the number of derivatives must be even \cite{BrysonHo1975,Schattler2012}, and 
\begin{align}
    \quad \mathbf{z}(t) = \left\{ 
    \begin{array}{ccl}
        \mathbf{x}(t) & , &\textrm{if the singular arc conditions do not depend on } \boldsymbol{\lambda},\\ 
        \left[\begin{array}{c} \mathbf{x}(t)\\ \boldsymbol{\lambda}(t)\end{array}\right] & , &\textrm{if the singular arc conditions depend on } \boldsymbol{\lambda}.
    \end{array}\right.
\end{align} 
A finite-order singular arc has $r \geq 1$, where $r$ is the order of the singular arc. Additionally, the generalized Legendre-Clebsch condition \cite{BrysonHo1975,Kelley1967,Kopp1965}
\begin{equation}
    (-1)^r\frac{\partial}{\partial u}[\psi] \geq 0, \quad r= 1,2,\ldots,
\end{equation}
must be satisfied over the duration of the singular arc. While it is possible for the order of the singular arc to be infinite, in this paper only finite-order singular arcs are considered.  

Now, consider a singular phase where $t \in [t_s^{\{p-1\}},t_s^{\{p\}}]$. For a singular arc of order $r \geq 1$, the singular arc conditions require the switching function and its time derivatives through order \(2r-1\) to vanish. Thus, the following entrance conditions must hold
\begin{equation}\label{eqn:entranceCons}
    \begin{aligned}
        \m{E}(\m{z}(t_s^{\{p-1\}}),t_s^{\{p-1\}}) = \begin{bmatrix}
            \phi(t_s^{\{p-1\}})\\
            \dot{\phi}(t_s^{\{p-1\}})\\
            \vdots\\
            \Bigg[\frac{\mathrm{d}^{(2r-1)}}{\mathrm{d}t^{(2r-1)}} \phi \Bigg] _{t_s^{\{p-1\}}}
        \end{bmatrix} = \m{0}.
    \end{aligned}
\end{equation}
The preceding development describes the continuous-time optimality conditions required to determine a singular control. The remainder of this section describes how these conditions are incorporated into the multiple-phase direct collocation formulation.

Consider now a singular phase where the singular arc conditions depend upon the costate.  Unlike regular and bang-bang phases, where only the state dynamics are included, in singular phases where the singular arc conditions depend upon the costate, the dynamics are comprised of both the state dynamics and the costate dynamics.  Consequently, in costate-dependent singular phases the dynamics are described using the {\em phase vector} 
\begin{equation} \label{eqn:augState}
    \mathbf{y}(t)= \begin{bmatrix}
        \mathbf{x}(t)\\\boldsymbol{\lambda}(t)
    \end{bmatrix} \in\mathbb{R}^{2n_x}.
\end{equation}
The corresponding phase dynamics are then given as
\begin{equation}
    \dot{\mathbf{y}}(t)= \begin{bmatrix}
        \dot{\mathbf{x}}(t)\\ \dot{\boldsymbol{\lambda}}(t)
    \end{bmatrix}= \begin{bmatrix}
        \mathbf{f}(\mathbf{x}(t),\mathbf{u}(t),t) \\ \mathbf{q}(\mathbf{x}(t),\boldsymbol{\lambda}(t), \mathbf{u}(t),t)
    \end{bmatrix} =\mathbf{r}(\mathbf{y}(t), \mathbf{u}(t),t),
\end{equation}
where the costate dynamics are those given in Eq.~\eqref{eqn:BolzaCostateDyn}. 

\subsection{Multiple-Phase Singular Optimal Control Problem}\label{sect:multiple-phase-singular}

Suppose that the phase structure of the optimal control problem is known and that the problem has been partitioned into a set of $P$ phases as described in Section~\ref{sec:multiphase}, where $\mathcal{P}=\{1,\ldots,P\}$ is the set of phase indices. Furthermore, let $\mathcal{S}\subseteq\mathcal{P}$ be the set of
singular phase indices, and let $\mathcal{S}_{\lambda}\subseteq\mathcal{S}$ be the subset of singular phases in which either the singular arc path constraint or the singular arc entrance conditions, as formulated, depend explicitly upon the costate. The remaining singular phases, $\mathcal{S}\setminus\mathcal{S}_{\lambda}$, are those in which all of the singular arc conditions are expressed independently of the costate. Finally, let $\mathcal{B}^{\{p\}}\subseteq\{1,\ldots,n_u\}$ be the set of indices of the control components that are bang-bang in phase $p\in\mathcal{P}$, and let
$\mathbf{u}_{b}^{\{p\}}\in\mathbb{R}^{n_u}$ denote the vector whose components $u_{b,i}^{\{p\}}$, $i\in\mathcal{B}^{\{p\}}$, are set to their known lower or upper control limits, as determined by the prescribed control structure.  Then the singular multiple-phase optimal control problem is stated as follows. Minimize
\begin{equation} \label{eqn:singMultBolzaObjt}
    \mathcal{J} = \mathcal{M}(\mathbf{x}^{\{1\}}(t_0),t_0,\mathbf{x}^{\{P\}}(t_f),t_f)+\sum_{p=1}^P\int_{t_s^{\{p-1\}}}^{t_s^{\{p\}}}{\mathcal{L}(\mathbf{x}^{\{p\}}(t),\mathbf{u}^{\{p\}}(t),t)\mathrm{d}t,}
\end{equation}
subject to the boundary conditions and control limits given in
Eqs.~\eqref{eqn:multBolzaBCt} and \eqref{eqn:multBolzaPCt},
the state phase continuity condition given in
Eq.~\eqref{eqn:multBolzaCont}, and the constraints
\begin{equation}
    \dot{\mathbf{x}}^{\{p\}}(t) = \mathbf{f}(\mathbf{x}^{\{p\}}(t),\mathbf{u}^{\{p\}}(t),t), \quad p \in \mathcal{P} ~\backslash ~\mathcal{S}_{\lambda},
\end{equation}
\begin{equation}
    \dot{\mathbf{y}}^{\{p\}}(t) = \mathbf{r}(\mathbf{y}^{\{p\}}(t),\mathbf{u}^{\{p\}}(t),t), \quad p \in \mathcal{S}_{\lambda},
\end{equation}
\begin{equation}\label{eqn:singmultBolzaBang}
u_i^{\{p\}}(t)=u_{b,i}^{\{p\}},
\qquad i\in\mathcal{B}^{\{p\}},\quad p\in\mathcal{P},
\end{equation}
\begin{equation} \label{eqn:singmultBolzaPCs}
    \psi ^{\{p\}}(\m{z}^{\{p\}}(t),\m{u}^{\{p\}}(t),t) = 0, \quad p \in \mathcal{S},
\end{equation}
\begin{equation} \label{eqn:singmultBolzaECs}
    \begin{aligned}
        \m{E}^{\{p\}} = \m{0}, \quad p\in \mathcal{S}.
    \end{aligned}
\end{equation}
It is seen that the multiple-phase optimal control problem described
in Eqs.~\eqref{eqn:singMultBolzaObjt}--\eqref{eqn:singmultBolzaECs} differs from the standard multiple-phase Bolza problem in the treatment of bang-bang and singular controls. Specifically, in each phase $p\in\mathcal{P}$, the control components whose indices belong to $\mathcal{B}^{\{p\}}$ are fixed at their
known limits. Phases in $\mathcal{S}$ include the singular arc
path constraint together with the singular arc entrance conditions,
which may or may not depend upon the costate, while in phases in
$\mathcal{S}_{\lambda}$ both the state and costate dynamics are
included.  Enforcement of the singular arc entrance conditions given in Eq.~\eqref{eqn:singmultBolzaECs}, together with the path constraint given in Eq.~\eqref{eqn:singmultBolzaPCs}, ensures that the switching function and all of its derivatives through order $2r$ vanish throughout the singular phase. Thus, the singular arc conditions are satisfied without requiring inclusion of the costate dynamics in the nonsingular phases.

A key point to establish now is that a globally optimal solution of the costate-augmented formulation given in Eqs.~\eqref{eqn:singMultBolzaObjt}--\eqref{eqn:singmultBolzaECs} is a globally optimal solution of the original Bolza optimal control problem given in Eqs.~\eqref{eqn:BolzaObjt}--\eqref{eqn:BolzaPCt}. The following proposition establishes this equivalence.  
\begin{proposition}
Let $(\mathbf{x}^{*},\mathbf{u}^{*})$ be a globally optimal solution of the Bolza optimal control problem given in Eqs.~\eqref{eqn:BolzaObjt}--\eqref{eqn:BolzaPCt}, where $(\mathbf{x}^{*},\mathbf{u}^{*})$ adheres to the multiple-phase control structure of the singular optimal
control problem given in Eqs.~\eqref{eqn:singMultBolzaObjt}--\eqref{eqn:singmultBolzaECs}.  Furthermore, suppose that, within the appropriate singular phases, the solution $(\mathbf{x}^{*},\mathbf{u}^{*})$ has an associated optimal costate $\boldsymbol{\lambda}^{*}$ that satisfies both the costate dynamics given in Eq.~\eqref{eqn:BolzaCostateDyn} and the singular arc conditions given in Eqs.~\eqref{eqn:diffCon} and \eqref{eqn:entranceCons}. Then the costate-augmented multiple-phase optimal control problem given in Eqs.~\eqref{eqn:singMultBolzaObjt}--\eqref{eqn:singmultBolzaECs} admits a globally optimal solution with the same globally optimal objective functional value as the original Bolza optimal control problem.  Moreover, the state and control associated with any globally optimal solution of the costate-augmented optimal control problem constitute a globally optimal solution of the original Bolza optimal control problem.
\end{proposition}

\begin{proof}
Let $\mathcal{J}^{*}$ be the globally optimal objective functional value of the original optimal control problem. In addition, let $\mathcal{J}_{\mathrm{CA}}^{*}$ be the infimum of the objective functional over all feasible solutions of the costate-augmented optimal control problem. Because the costate-augmented optimal control problem includes the state dynamics, boundary conditions, and control limits of the original optimal control problem, and the phase continuity conditions on the state given in Eq.~\eqref{eqn:multBolzaCont}, the solution $(\mathbf{x},\mathbf{u})$ associated with any feasible solution of the costate-augmented optimal
control problem is also a feasible solution of the original Bolza optimal control problem. Then, because the objective functionals are the same in both the original Bolza optimal control problem and the costate-augmented optimal control problem, $\mathcal{J}_{\mathrm{CA}}^{*}$ can be no smaller than $\mathcal{J}^{*}$, that is, 
\begin{equation}\label{eqn:prop-inequality-1}
    \mathcal{J}_{\mathrm{CA}}^{*} \geq \mathcal{J}^{*}.
\end{equation}
Next, let $(\mathbf{x}^{*},\mathbf{u}^{*})$ be the globally optimal solution of the original optimal control problem with associated optimal costate $\boldsymbol{\lambda}^{*}$.  By assumption, the solution
$(\mathbf{x}^{*},\mathbf{u}^{*})$ adheres to the prescribed multiple-phase control structure and, within the appropriate singular phases, the associated costate $\boldsymbol{\lambda}^{*}$ satisfies both the costate dynamics given in Eq.~\eqref{eqn:BolzaCostateDyn} and the singular arc conditions given in Eqs.~\eqref{eqn:diffCon} and \eqref{eqn:entranceCons}.  As a result, the solution $(\mathbf{x}^{*},\mathbf{u}^{*})$, together with the costate $\boldsymbol{\lambda}^{*}$ restricted to phases $p\in\mathcal{S}_{\lambda}$, is a feasible solution of the costate-augmented optimal control problem.  Then, because the objective functional does not depend upon the costate, the objective functional value associated with this feasible solution is $\mathcal{J}^{*}$ and, because $\mathcal{J}_{\mathrm{CA}}^{*}$ is the infimum over all feasible solutions of the costate-augmented optimal control problem, $\mathcal{J}_{\mathrm{CA}}^{*}$ cannot be greater than the globally optimal objective functional value $\mathcal{J}^{*}$, that is,
\begin{equation}\label{eqn:prop-inequality-2}
    \mathcal{J}_{\mathrm{CA}}^{*} \leq \mathcal{J}^{*}.
\end{equation}
Combining the inequalities in Eqs.~\eqref{eqn:prop-inequality-1} and \eqref{eqn:prop-inequality-2} gives
\begin{equation}
    \mathcal{J}_{\mathrm{CA}}^{*} = \mathcal{J}^{*}.
\end{equation}
Consequently, the solution $(\mathbf{x}^{*},\mathbf{u}^{*})$, together with the costate $\boldsymbol{\lambda}^{*}$ restricted to phases $p\in\mathcal{S}_{\lambda}$, is a globally optimal solution of the costate-augmented optimal control problem. Finally, the state and control associated with any globally optimal solution of the costate-augmented optimal control problem are feasible for the original optimal control problem and yield the objective functional value $\mathcal{J}^{*}$. Therefore, they constitute a globally optimal solution of the original optimal control problem.
\end{proof}

It is important to understand what Proposition~1 states and does not state.  Under the stated assumptions, Proposition~1 states that the state and control of any globally optimal solution of the continuous costate-augmented optimal control problem given in Eqs.~\eqref{eqn:singMultBolzaObjt}--\eqref{eqn:singmultBolzaECs} are also a globally optimal solution of the original Bolza optimal control problem given in Eqs.~\eqref{eqn:BolzaObjt}--\eqref{eqn:BolzaPCt}. On the other hand, Proposition~1 does not imply that a numerical method used to solve the costate-augmented optimal control problem will converge to a globally optimal solution.  Furthermore, Proposition~1 does not establish that the costates associated with the two formulations are equal.
\section{Numerical Solution via Integral LGL Collocation} \label{sec:LGLI}

The continuous-time costate-dependent multiple-phase optimal control problem developed in Section~\ref{sec:costateAug} is now transcribed into a finite-dimensional NLP using the LGL-I collocation method described in Ref.~\cite{AbadiaDoyleRao2026}. While other collocation methods can be used to solve optimal control problems with nonsmooth solutions, LGL-I is particularly well-suited for approximating control discontinuities when used in a multiple-phase formulation because the LGL-I method includes control values at both endpoints of each phase.  As a result, using LGL-I collocation, distinct values of the control are obtained on both the left-hand side and right-hand side of the discontinuity. 

The NLP arising from transcribing the optimal control problem to an NLP using LGL-I collocation is formulated as follows.  First, each phase $\mathcal{P}_p = [t_s^{\{p-1\}}, t_s^{\{p\}}], ~p \in \mathcal{P},$ is mapped to $\tau \in [-1, +1]$ using the affine transformation
\begin{equation}
    \tau = 2 \left(\frac{t-t_s^{\{p-1\}}}{t_s^{\{p\}}-t_s^{\{p-1\}}}\right)-1.
\end{equation}
Each phase is then divided into $K^{\{p\}}$ mesh intervals, denoted by $\C{I}_k = [T_{k-1},T_k],$ $k = 1,\ldots,K^{\{p\}}$, each of which is mapped to $s \in [-1,+1]$. Let $\mathbf{X}_j^{(k)}$, $\mathbf{Y}_j^{(k)}$, and $\mathbf{U}_j^{(k)}$ denote the state, phase vector, and control approximations, respectively, at the $j$th LGL point $s_j^{(k)}\in[-1,+1]$ in mesh interval $\mathcal{I}_k$ of phase $\mathcal{P}_p$, where $j=1,\ldots,N_k^{\{p\}}$ and $N_k^{\{p\}}$ is the number of LGL points in mesh interval $\C{I}_k$. Similarly, let $\mathbf{Z}_j^{(k)}$ and $\mathbf{G}_j^{(k)}$ be the generic phase variable and generic vector field, respectively, at the $j^{th}$ LGL point. These quantities are defined as
\begin{align}
    \quad \mathbf{Z}_j^{(k)} = \begin{cases}
        \mathbf{X}_j^{(k)},\quad p \notin \mathcal{S}_{\lambda},\\ 
        \mathbf{Y}_j^{(k)}, \quad p \in \mathcal{S}_{\lambda},
    \end{cases}, \quad \mathbf{G}_j^{(k)} = \begin{cases}
        \mathbf{F}_j^{(k)},\quad p \notin \mathcal{S}_{\lambda},\\ 
        \mathbf{R}_j^{(k)}, \quad p \in \mathcal{S}_{\lambda},
    \end{cases},
\end{align}
where $\mathbf{F}_j^{(k)} = \mathbf{f}(\mathbf{X}_j^{(k)},\mathbf{U}_j^{(k)},t_j^{(k)})$ and $\mathbf{R}_j^{(k)} = \mathbf{r}(\mathbf{Y}_j^{(k)},\mathbf{U}_j^{(k)},t_j^{(k)})$. Using the LGL-I collocation method of Ref.~\cite{AbadiaDoyleRao2026}, the integral approximation of the generic phase dynamics can be expressed in matrix form as 
\begin{equation}\label{LGL-I-compact-form}
    \mathbf{Z}^{(k)}_{2:N_k^{\{p\}}} = \mathbf{1}^{(k)}\mathbf{Z}_1^{(k)}+\frac{t_s^{\{p\}}-t_s^{\{p-1\}}}{2}\frac{T_k-T_{k-1}}{2}\tilde{\mathbf{A}}^{(k)}\mathbf{G}_{1:N_k^{\{p\}}}^{(k)}, \quad k = 1,\ldots,K^{\{p\}},
\end{equation}
where $\tilde{\mathbf{A}}^{(k)}\in\mathbb{R}^{(N_k^{\{p\}}-1)\times N_k^{\{p\}}}$ is obtained by removing the first row of the Axelsson integration matrix $\mathbf{A}^{(k)}$~\cite{Axelsson1964}, and $\mathbf{1}^{(k)} \in \mathbb{R}^{(N_k^{\{p\}}-1)\times 1}$ is a column vector of ones. The generic phase variables at shared mesh points within each phase are identified, so continuity between adjacent mesh intervals is enforced implicitly. Continuity in the state between adjacent phases $\mathcal{P}_{p}$ and $~\mathcal{P}_{p+1}$ is then enforced with the condition 
\begin{equation} \label{eqn:phaseContinuityLGL}
    \mathbf{X}_{N^{\{p\}}}^{\{p\}} = \mathbf{X}_1^{\{p+1\}}, \quad p = 1,\ldots, P-1,
\end{equation}
where \( N^{\{p\}} = \sum_{k=1}^{K^{\{p\}}}N_k^{\{p\}}\) is the total number of stacked LGL entries across all mesh intervals in phase $\mathcal{P}_p$, including repeated entries at shared mesh points. Using the generic phase variables defined above, the following NLP arises from the LGL-I approximation of the costate-dependent singular optimal control problem. Minimize the objective functional
\begin{equation}\label{eqn:NLPobj}
        \mathcal{J} = \mathcal{M}(\mathbf{X}_1^{\{1\}},t_0,\mathbf{X}_{N^{\{P\}}}^{\{P\}},t_f)+ \sum^{P}_{p=1}\frac{t_s^{\{p\}}-t_s^{\{p-1\}}}{2} \sum_{k=1}^{K^{\{p\}}}\frac{T_k - T_{k-1}}{2} \sum_{j=1}^{N_k^{\{p\}}}w_j^{(k)}\C{L}(\m{X}_j^{(k)},\m{U}_j^{(k)},t_j^{(k)}),
\end{equation}
subject to the boundary conditions and control limits given in
Eqs.~\eqref{eqn:multBolzaBCt} and \eqref{eqn:multBolzaPCt},
the bang-bang control constraints given in
Eq.~\eqref{eqn:singmultBolzaBang}, the continuity condition given
in Eq.~\eqref{eqn:phaseContinuityLGL}, the singular arc conditions
given in Eqs.~\eqref{eqn:singmultBolzaPCs} and
\eqref{eqn:singmultBolzaECs}, and the dynamic constraints
\begin{equation}\label{eqn:NLPdelta}
    \boldsymbol{\Theta}^{\{p\}}\mathbf{Z}^{\{p\}} - \frac{t_s^{\{p\}}-t_s^{\{p-1\}}}{2}\mathbf{T}^{\{p\}}\tilde{\mathbf{A}}^{\{p\}}\mathbf{G}^{\{p\}}  = \mathbf{0}, \quad p \in \mathcal{P},
\end{equation}
where $\boldsymbol{\Theta}^{\{p\}}\in \mathbb{R}^{(N^{\{p\}}-K^{\{p\}})\times N^{\{p\}}}$ is a block diagonal matrix where the blocks corresponding to mesh interval $k$ are written as $[-\mathbf{1}^{(k)} \quad \mathbf{I}_{N_k^{\{p\}}-1}]$, $\mathbf{I}_{N_k^{\{p\}}-1} \in \mathbb{R}^{(N_k^{\{p\}}-1)\times (N_k^{\{p\}}-1)}$ is the identity matrix, $\m{T}^{\{p\}} \in \mathbb{R}^{(N^{\{p\}}-K^{\{p\}})\times (N^{\{p\}}-K^{\{p\}})}$ is a diagonal matrix of scaling factors given by
\begin{equation}
    \m{T}^{\{p\}} = \text{diag}\Bigg[\frac{T_1-T_0}{2} \m{I}_{N_1^{\{p\}}-1}, \ldots ,\frac{T_{K^{\{p\}}}-T_{K^{\{p\}}-1}}{2} \m{I}_{N^{\{p\}}_{K^{\{p\}}}-1} \Bigg],
\end{equation}
where $\tilde{\mathbf{A}}^{\{p\}}\in \mathbb{R}^{(N^{\{p\}}-K^{\{p\}})\times N^{\{p\}}}$ is a block diagonal matrix containing the integration matrices $\tilde{\mathbf{A}}^{(k)}$ for each mesh interval, and $w_j^{(k)}$ is the LGL quadrature weight associated with the $j^{th}$ LGL point in mesh interval $\C{I}_k$ of phase $\C{P}_p$. In singular phases, the path constraint \(\psi^{\{p\}}=0\) is enforced at the LGL points, while the entrance conditions \(\mathbf E^{\{p\}}=\mathbf 0\) are enforced at the beginning of the singular phase.


\section{Numerical Examples} \label{sec:example}
In this section, the costate augmentation (CA) method described in Section~\ref{sec:costateAug} is studied using three benchmark problems containing bang-bang and singular controls. 
The first example has a singular-bang control structure, where the singular control is costate-dependent and an analytic control is available.  The second example has a bang-singular-bang control structure, where the singular control is also costate-dependent but a closed-form expression for the optimal control cannot be obtained.  
The third example has a bang-singular control structure, where the singular control depends only on the state and has an analytic solution for the switch time.  Finally, for all examples, the costate obtained in the singular phase using the CA method is compared against the costate obtained via the transformation of the Lagrange multipliers associated with the collocation equations of the state dynamics as given in Ref.~\cite{AbadiaDoyleRao2026}.  The costate obtained in the singular phase using the method of this paper is referred to as the CA costate while the costate obtained via the transformation of the Lagrange multipliers associated with the collocation of the state dynamics is referred to as the LM costate \cite{AbadiaDoyleRao2026}. 

All numerical results shown in this section were obtained using the general-purpose optimal control software $\mathbb{GPOPS-II}$~\cite{Patterson2014} with the aforementioned Integral Legendre-Gauss-Lobatto (LGL-I) collocation method \cite{AbadiaDoyleRao2026}, the NLP solver IPOPT \cite{BieglerZavala2009} in full Newton mode, the linear solver MUMPS, and the mesh refinement method of Ref.~\cite{LiuRao2018}. Furthermore, a mesh refinement accuracy tolerance of  $10^{-6}$ and an NLP solver tolerance of $10^{-7}$ are used, and all first and second derivatives required by IPOPT are supplied using the open-source algorithmic differentiation software \textit{ADiGator}~\cite{Weinstein2017}.  Finally, all computations were performed using MATLAB R2024a on a 2023 Apple M3 MacBook Pro running macOS Sonoma Version 14.8.5 with 36 GB RAM. 


\subsection{Methods for Comparative Analysis} \label{sec:compMethods}

This section describes three methods for solving singular optimal control problems that are used for comparison against the costate augmentation (CA) method of this paper. The three methods are given as follows: (1) single-phase (SP) method; (2) quadratic regularization (QR) method; and (3) total variation regularization (TVR) method. Each of these methods is now described briefly. 

\subsubsection{Single-Phase (SP) Method}\label{sec:sp-method}

The single-phase method solves the optimal control problem using a single-phase problem formulation and does not incorporate any a priori information regarding the control structure. The control is treated as a standard optimization variable over the entire time horizon, where no distinction is made between regular, bang-bang, or singular solutions. For optimal control problems with a nonsmooth control, this approach often produces oscillatory (chattering) control approximations or otherwise inaccurate solutions. The SP method is included as a baseline for comparison and illustrates why additional techniques are required to accurately solve singular optimal control problems.

\subsubsection{Quadratic Regularization (QR) Method}\label{sec:qr-method}

The quadratic regularization method is based on the multiple-domain regularization method developed in Ref.~\cite{PagerRao2022}. First, the domain is  partitioned into multiple domains based on the control structure, where each domain corresponds to a control that is either regular, bang-bang, or singular. In bang-bang domains, the control is constrained to the known upper or lower bound. A regularization technique is then used in the singular domains to approximate the singular control.  The singular optimal control problem is approximated with a nonsingular problem where the objective functional has the form
\begin{equation}\label{eqn:regularization}
\mathcal{J}_{\mathrm{QR}} = \mathcal{J} + \delta
= \mathcal{J} + \frac{\epsilon}{2}
\int_{t_s^{\{p-1\}}}^{t_s^{\{p\}}}
(u-\alpha_i)^2\mathrm{d}t,
\end{equation}
where the second term in Eq.~\eqref{eqn:regularization} is used to regularize the control.  Furthermore, for $i\geq 2$, $\alpha_i(t)$ is an interpolation of the control obtained on iteration $i-1$, where $\alpha_1(t)=0$. The regularization procedure terminates when the quadratic regularization term, $\delta$, satisfies a prescribed stopping criterion or if $\delta$ remains nearly the same in value over three consecutive iterations. Finally, the user-defined parameter $\epsilon$ is chosen to be sufficiently small such that the control obtained using the QR method is in close proximity to the singular control. 
Further details on the QR method can be found in Ref.~\cite{PagerRao2022}.  


\subsubsection{Total Variation Regularization (TVR) Method}\label{sec:tvr-method}

The total variation regularization method is based on the bounded-variation regularization approach developed in Ref.~\cite{AtkinsAghaeeHager2020}. In the method of Ref.~\cite{AtkinsAghaeeHager2020}, the optimal control problem is approximated using a forward Euler method and the sum of the absolute differences in the control between adjacent time steps is added to the objective functional. In this paper, a modification of the method of Ref.~\cite{AtkinsAghaeeHager2020} is employed so that the objective functional is modified in a singular phase $p\in\mathcal{S}$, where
$t\in[t_s^{\{p-1\}},t_s^{\{p\}}]$, as
\begin{equation}\label{eqn:Jtvr}
    \mathcal{J}_{\mathrm{TVR}} = \mathcal{J} + \eta
    = \mathcal{J} + \epsilon
    \int_{t_s^{\{p-1\}}}^{t_s^{\{p\}}}
    \left|\frac{\mathrm{d}u}{\mathrm{d}t}\right|\mathrm{d}t
    = \mathcal{J} + \epsilon
    \int_{t_s^{\{p-1\}}}^{t_s^{\{p\}}}
    |w(t)|\mathrm{d}t,
\end{equation}
where $u(t)$ is treated as an additional state and $w(t)=\mathrm{d}u/\mathrm{d}t$ becomes a pseudo-control. Furthermore, the following substitution is made in Eq.~\eqref{eqn:Jtvr} to eliminate the nondifferentiability of the absolute value function \cite{Boyd2004,Betts2010,Sakawa1999}:
\begin{equation}\label{eqn:tvr-w-replacement}
    w(t)=w_1(t)-w_2(t),\quad w_1(t)\geq 0,\quad w_2(t)\geq 0.
\end{equation}
The absolute value $|w(t)|$ in Eq.~\eqref{eqn:Jtvr} is then replaced with $w_1(t)+w_2(t)$, where it is noted that $|w(t)|=w_1(t)+w_2(t)$ at the optimal solution. Similar to the QR method, the TVR method does not explicitly enforce the singular arc conditions but instead recovers an approximation of the singular control through regularization.

\subsubsection{Maximum Absolute Pointwise Control Error}\label{sec:implementation-of-comparative-methods}

When using the SP method, a single-phase optimal control problem is solved with no additional assumptions about the control.  When using the QR, TVR, and CA methods, the optimal control problem is partitioned into regular, bang-bang, and singular phases using a priori knowledge of the control structure. Regular controls are solved using standard methods. Bang-bang controls are fixed at their respective limits, while the singular phases are solved using the corresponding QR, TVR, or CA formulation.  Finally, when an analytic solution for the optimal control is available, the accuracy of the control approximation is quantified using the following maximum absolute pointwise error at the LGL points in each phase:
\begin{equation}\label{eqn:maxErr}
    e_{\max} =
    \max_{\substack{
        p\in\mathcal{P}\\
        k=1,\ldots,K^{\{p\}}\\
        j=1,\ldots,N_k^{\{p\}}
    }} \Big|U_j^{(k)}-u^{*\{p\}}(t_j^{(k)})\Big|,
\end{equation}
where $U_j^{(k)}$ and $u^{*\{p\}}(t_j^{(k)})$ are the control approximation and the analytic optimal control, respectively, in phase $\mathcal{P}_p$, evaluated at the $j$th LGL point in mesh interval $k$ of phase $\mathcal{P}_p$.

\subsection{Example 1: Plant Problem} \label{ex: plant}

Consider the following optimal control problem \cite{AtkinsAghaeeHager2020,King1982}: minimize
\begin{equation}
    \mathcal{J} = -\int_0^T \ln(x_2(t))\text{d}t,
\end{equation}
subject to the dynamic constraints
\begin{equation}
    \begin{aligned}
        \dot{x}_1(t) &= u(t)x_1(t), \\ \dot{x}_2(t) &= (1-u(t))x_1(t),
    \end{aligned}
\end{equation}
the control constraint
\begin{equation}
    0 \leq u(t) \leq 1,
\end{equation}
and boundary conditions
\begin{equation}
    \begin{aligned}
        x_1(0) &= 4, & x_1(T) &= \text{Free},\\
        x_2(0) &= 1, & x_2(T) &= \text{Free},
    \end{aligned}
\end{equation}
where $T=5$. For this problem, the control $u$ has a singular-bang structure, so the singular arc conditions must be derived. For compactness, explicit time dependence is suppressed in the following derivation. The switching function is written as follows:
\begin{equation}
    \phi = x_1(\lambda_1 - \lambda_2).
\end{equation}
Differentiating the switching function with respect to time yields
\begin{align}\label{eqn:plant-phidot}
    \dot{\phi} &= -x_1\lambda_2 - \frac{x_1}{x_2},\\ \label{eqn:plant-phiddot}
    \Ddot{\phi} &= \left(-x_1\lambda_2 - \frac{x_1}{x_2} - \frac{x_1^2}{x_2^2}\right)u - \frac{x_1}{x_2} + \frac{x_1^2}{x_2^2}.
\end{align}
It is seen from Eqs.~\eqref{eqn:plant-phidot} and \eqref{eqn:plant-phiddot} that the singular control first appears in the second derivative of the switching function and is a function of both the state and costate.  Consequently, in order to apply the CA method, the costate dynamics must also be derived and are given as
\begin{equation}
    \begin{aligned}
        \dot{\lambda}_1 &= (\lambda_2 - \lambda_1)u - \lambda_2, \\
        \dot{\lambda}_2 &= \frac{1}{x_2}, 
    \end{aligned}
\end{equation}
and the costate dynamics must be augmented to the state dynamics in the singular phase.  Because the first phase of the problem is singular, the entrance conditions $\phi(t_0) = 0$ and $\dot{\phi}(t_0) = 0$ are enforced, while $\Ddot{\phi}=0$ in Eq.~\eqref{eqn:plant-phiddot} is imposed as a path constraint in the singular phase.  Furthermore, for this problem the optimal control is given analytically as \cite{AtkinsAghaeeHager2020}
\begin{equation}\label{eqn:plant-analytic-control}
    u^* = \begin{cases}
        \displaystyle 1-\frac{1}{T-t-1}, & 0 \leq t \leq t_s^{\{1\}},\\
        0, & t_s^{\{1\}}\leq t \leq T. 
    \end{cases}
\end{equation}
Finally, the accuracies of the various methods are compared against the exact control shown in Eq.~\eqref{eqn:plant-analytic-control}. 

Using the condition $\dot{\phi}=0$ in Eq.~\eqref{eqn:plant-phidot}, it is seen that the costate can be eliminated algebraically from Eq.~\eqref{eqn:plant-phiddot}, thus leading to an expression for the singular control that depends upon only the state.  Note, however, that such a simplification is possible only with algebraic manipulation and substitution, whereas such a simplification is not performed if the derivatives of the switching function are computed using a source transformation algorithmic differentiation method such as that used by {\em ADiGator} \cite{Weinstein2017}.  Consequently, a particular advantage of the CA method is that such algebraic manipulation is not required and the condition $\Ddot{\phi}=0$ in Eq.~\eqref{eqn:plant-phiddot} can be enforced directly as a path constraint without the need to eliminate the costate.  

\begin{figure}[htbp]
    \centering
    \includegraphics[width=1\linewidth]{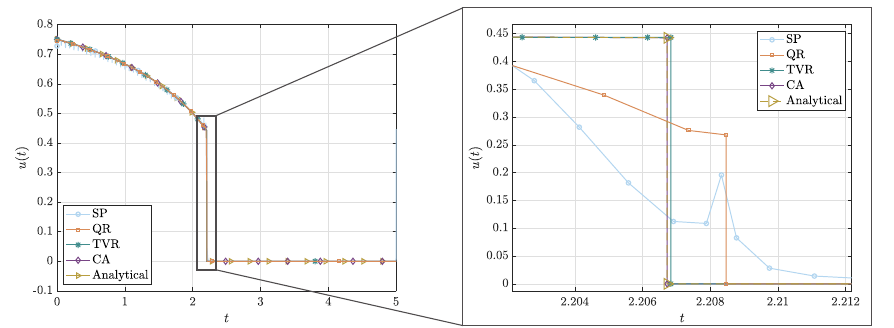}
    \caption{Control for Example 1 using the SP, QR ($\epsilon = 10^{-4}$), TVR ($\epsilon = 10^{-7}$), and CA methods.}
    \label{fig:u_plant}
\end{figure}

\begin{figure}[htbp]
     \centering
     \begin{subfigure}{0.49\textwidth}
         \centering
         \includegraphics[width=\textwidth]{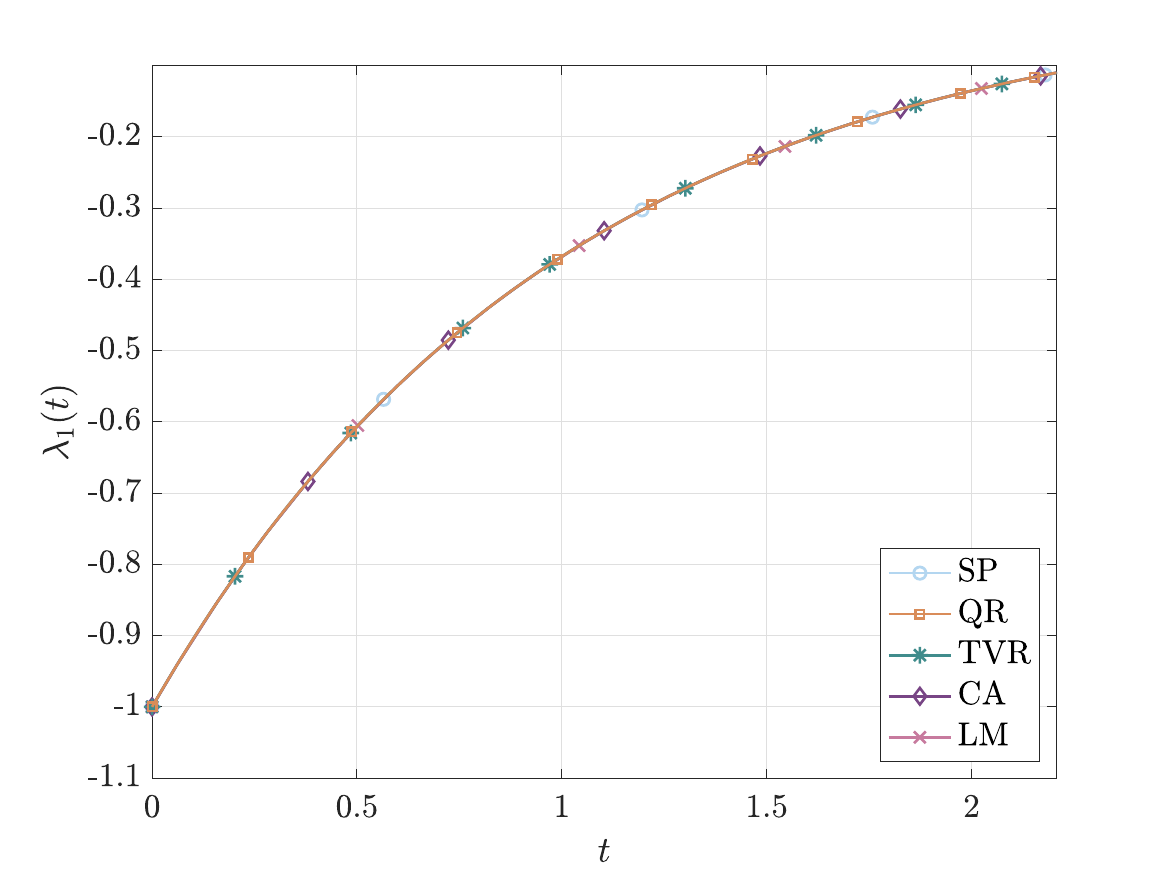}
         \caption{Optimized costate, $\lambda_1$.}
         \label{fig:co1_plant}
     \end{subfigure}
     \hfill
     \begin{subfigure}{0.49\textwidth}
         \centering
         \includegraphics[width=\textwidth]{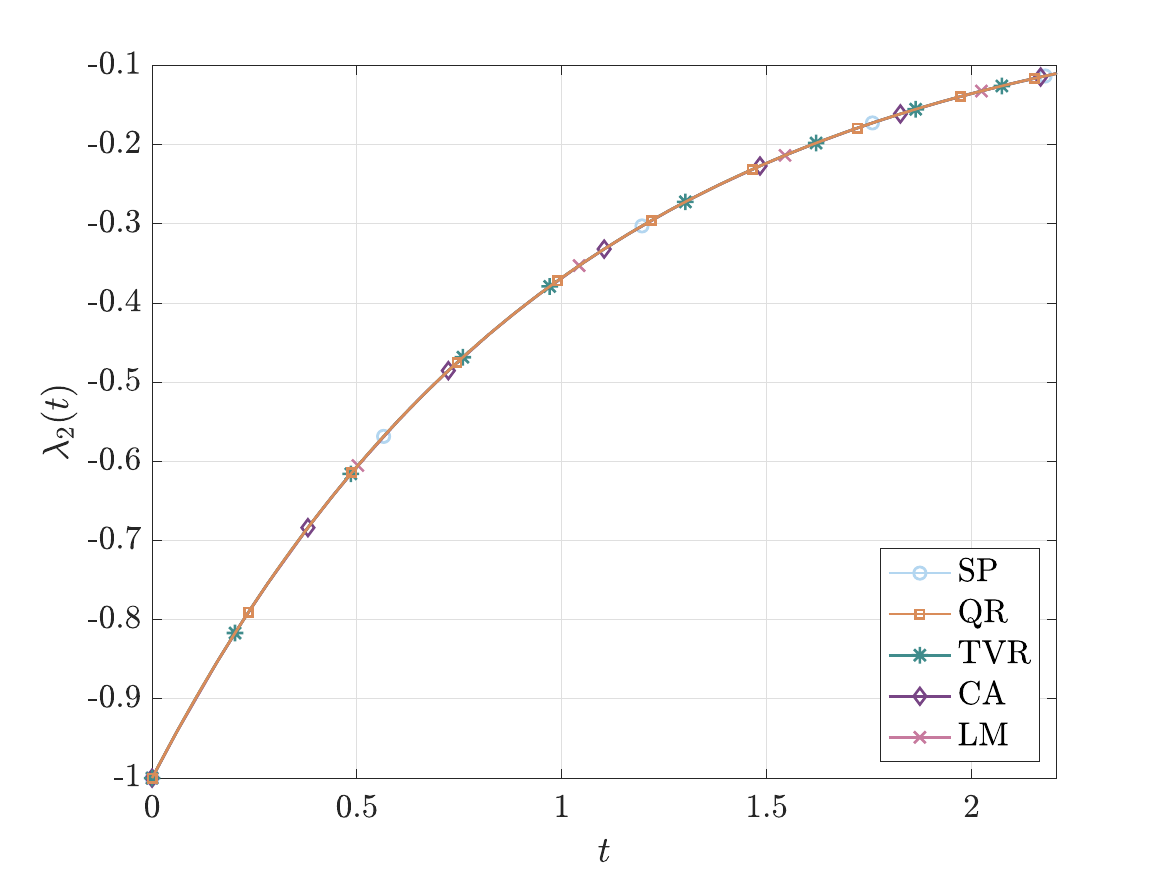}
         \caption{Optimized costate, $\lambda_2$.}
         \label{fig:co2_plant}
     \end{subfigure}
     \caption{Comparison of the SP, QR ($\epsilon = 10^{-4}$), TVR ($\epsilon = 10^{-7}$), CA, and LM costate approximations in the singular phase for Example 1.}
     \label{fig:costates_plant}
\end{figure}

The control and costate components obtained using all four methods are shown in Figs.~\ref{fig:u_plant} and \ref{fig:costates_plant}, respectively, where a stopping tolerance $\delta_\mathrm{tol} = 10^{-10}$ is used for the QR method. The solutions and $e_{\max}$ values for each method are then compared in Table~\ref{tab:plantComp}.

\renewcommand{\arraystretch}{1.3}
\begin{table}[htbp]
    \centering
    \normalsize
    \caption{Comparison of computational results for Example 1.}
    \begin{tabular}{|c|c|c|c|c|c|c|}
    \hline \hline
    & $t_s^{\{1\}}$ & $\mathcal{J}^*$ & $\epsilon$ & $\delta$ & $\eta$ & $e_{\max}$\\
    \hline \hline
    SP & - & $-11.8146$ & - & - & - & -\\
    \hline \hline
    QR & $2.2138$ & $-11.8146$ & $10^{-2}$ & $3.668\times10^{-8}$ & - & $1.818\times 10^{-1}$ \\
    \hline
    QR & $2.2091$ & $-11.8146$ & $10^{-3}$ & $9.115\times10^{-10}$ & - & 
    $1.767\times 10^{-1}$ \\
    \hline
    QR & $2.2085$ & $-11.8146$ & $10^{-4}$ & $1.499\times10^{-13}$ & - & 
    $1.741\times 10^{-1}$ \\
    \hline
    QR & $2.2101$ & $-11.8146$ & $10^{-5}$ & $1.665\times10^{-14}$ & - & $3.553\times 10^{-1}$\\
    \hline \hline
    TVR & $2.1977$ & $-11.8146$ & $10^{-4}$ & - & $2.437\times 10^{-5}$ & $5.412\times 10^{-2}$\\
    \hline
    TVR & $2.2055$ & $-11.8146$ & $10^{-5}$ & - & $3.262\times 10^{-5}$ & $1.183\times 10^{-2}$\\
    \hline
    TVR & $2.2065$ & $-11.8146$ & $10^{-6}$ & - & $3.475\times 10^{-6}$ & $8.892\times 10^{-3}$\\
    \hline
    TVR & $2.2068$ & $-11.8146$ & $10^{-7}$ & - & $1.073\times 10^{-6}$ & $2.492\times 10^{-3}$\\
    \hline \hline
    CA & $2.2067$ & $-11.8146$ & - & - & - & $4.937\times10^{-8}$\\
    \hline \hline
    Ref.~\cite{AtkinsAghaeeHager2020} 
    & $2.2067$ & $-11.7874$ & - & - & - & -\\
    \hline \hline
    \end{tabular}
    \label{tab:plantComp}
\end{table}

It is seen for this example that the TVR and CA methods produce a control that 
agrees closely with the analytic solution, with the CA method producing the most accurate pointwise approximation (see Fig.~\ref{fig:u_plant}). The TVR solution generally approaches the analytic solution as $\epsilon$ decreases and provides a more accurate approximation than the QR method. For the smallest value of $\epsilon$, the TVR method nearly recovers the analytic switch time and produces an objective value that agrees with that obtained using the CA method to the precision reported in Table~\ref{tab:plantComp}.  In contrast, although the control obtained using the QR method follows the general behavior of the analytic solution, it exhibits much larger pointwise errors than those obtained using either the TVR or CA method. Furthermore, as seen in Table 1, \(e_{\max}\) does not decrease monotonically as \(\epsilon\) decreases. Next, the SP method produces a control that has the same general behavior of the analytic control but  exhibits oscillations in the singular region.  Finally, Fig.~\ref{fig:u_plant} shows that the CA control is visually indistinguishable from the analytic solution, even in the enlarged view near the switch time.  It is noted that the objective values obtained using all of the methods are in close proximity to one another 
while the TVR solution obtained in Ref.~\cite{AtkinsAghaeeHager2020} was found to be $-11.787362$ (where it is noted in Table~\ref{tab:plantComp} that the optimal objective given in Ref.~\cite{AtkinsAghaeeHager2020} was obtained using an Euler forward method).  Unlike the discretization used in Ref.~\cite{AtkinsAghaeeHager2020}, the discretization used in this paper employs a more accurate LGL quadrature, which may account for the difference in the optimal objective functional values. 


\subsection{Example 2: SIR Problem} \label{ex: SIR}
Consider the following optimal control problem
\cite{AtkinsAghaeeHager2020,LedzewiczAghaee2016,BrauerCastillo2001}. Minimize
\begin{equation}
    \mathcal{J} = \int_0^T(aI(t)+bu(t)+cv(t))\text{d}t,
\end{equation}
subject to dynamic constraints
\begin{equation}
    \begin{aligned}
        \dot{S}(t) &= \gamma N(t) - \nu S(t) - \beta \frac{I(t)S(t)}{N(t)} + \rho R(t) - \kappa S(t)u(t),\\
        \dot{I}(t) &= \beta \frac{I(t)S(t)}{N(t)} - (\nu + \mu)I(t) - \alpha I(t) - \eta I(t) v(t),\\
        \dot{R}(t) &= -\nu R(t) - \rho R(t) + \kappa S(t)u(t) + \alpha I(t) + \eta I(t) v(t),
    \end{aligned}
\end{equation}
the control constraints
\begin{equation}
    \begin{aligned}
        0 \leq &~ u(t) \leq 1,\\
        0 \leq &~ v(t) \leq 1,
    \end{aligned}
\end{equation}
and boundary conditions
\begin{equation}
    \begin{aligned}
        S(0) &= 1000, & S(T) &= \text{Free},\\
        I(0) &= 10, & I(T) &= \text{Free},\\
        R(0) &= 0, & R(T) &= \text{Free}.
    \end{aligned}
\end{equation}
where $T=50$.  Furthermore, let $N(t)=S(t)+I(t)+R(t)$.  
Further details regarding the model and its parameters can be found in Refs.~\cite{AtkinsAghaeeHager2020,LedzewiczAghaee2016,BrauerCastillo2001}. For this problem, the control $u$ has a bang-singular-bang structure, while the control $v$ has a bang-bang structure. Because $u$ is singular, 
in order to apply the CA method of this paper the singular arc conditions must be derived. 
The switching function for the control $u$ is given as
\begin{equation} \label{eqn:phi_SIR}
    \phi_u = b + (\lambda_R - \lambda_S)\kappa S.
\end{equation}
Differentiating the switching function with respect to time yields
\begin{equation} \label{eqn:phidot_SIR}
    \begin{aligned}
        \dot{\phi}_u &= \kappa \Bigg[ (\lambda_R - \lambda_S)(\gamma N + \rho(S+R))+ (\lambda_I - \lambda_R)\beta \frac{IS}{N}\Bigg],\\
        \ddot{\phi}_u &= \kappa\Bigg[ A\Big[(\nu + \rho)D + \beta \frac{I}{N}(\lambda_I - \lambda_S)\Big] + D \dot{A} + B\dot{E} + E\dot{B}_0 + \kappa u (DA-EB)\Bigg],
    \end{aligned}
\end{equation}
where 
\begin{equation}\label{eqn:phiddot_SIR}
    \begin{aligned}
        A &= \gamma N + \rho(S+R),\\
        B &= \beta \frac{IS}{N},\\[1pt]
        D &= \lambda_R - \lambda_S,\\[5pt]
        E &= \lambda_I - \lambda_R,\\
        \dot{A} &= (\gamma+\rho) \Big[(\gamma-\nu)N-\mu I\Big]- \rho I \Bigg[ \beta \frac{S}{N} - (\nu + \mu + \alpha) - \eta v\Bigg],\\
        \dot{B}_0 &= \frac{\beta}{N}\Bigg[ I(\gamma N - \nu S- B+\rho R) + S(B-(\nu + \mu + \alpha)I - \eta I v)\Bigg] - \beta \frac{IS}{N^2}\Big[(\gamma-\nu)N-\mu I\Big],\\
        \dot{E} &= -a + \lambda_I\left(\alpha + \eta v + \mu + \nu - \beta \frac{S}{N}\right) - \lambda_R(\alpha + \eta v + \nu + \rho) + \lambda_S\left(\rho + \beta \frac{S}{N} \right).
    \end{aligned}
\end{equation}
Because the control first appears in the second derivative of the switching function, the solution to this problem contains a first-order singular arc with a costate-dependent singular control.  Next, the costate dynamics are given as
\begin{equation}
    \begin{aligned}
        \dot{\lambda}_S &= \lambda_S\left( -\gamma + \nu + \beta \frac{I}{N} - \beta \frac{IS}{N^2} + \kappa u\right) + \lambda_I\left( \beta \frac{IS}{N^2} - \beta \frac{I}{N}\right) - \lambda_R\kappa u,\\
        \dot{\lambda}_I &= - a + \lambda_S \left( -\gamma + \beta \frac{S}{N} - \beta \frac{IS}{N^2}\right) + \lambda_I \left(-\beta \frac{S}{N} + \beta \frac{IS}{N^2} + (\nu + \mu + \alpha) + \eta v\right) - \lambda_R(\alpha + \eta v),\\
        \dot{\lambda}_R &= -\lambda_S \left( \gamma + \beta \frac{IS}{N^2} + \rho\right) + \lambda_I \left( \beta \frac{IS}{N^2}\right) + \lambda_R(\nu + \rho).
    \end{aligned}
\end{equation}
For the CA method, the costate dynamics are augmented to the state dynamics and the path constraint $\ddot{\phi}_u= 0$ is enforced while the entrance conditions $\phi_u(t_s^{\{2\}}) = 0$ and $\dot{\phi}_u (t_s^{\{2\}}) = 0$ are also enforced at the start of the singular phase.  For the QR method, the stopping tolerance for the quadratic regularization term is $\delta_\mathrm{tol} = 10^{-5}$. 

\begin{figure}[htbp]
     \centering
     \begin{subfigure}{0.49\textwidth}
         \centering
         \includegraphics[width=\textwidth]{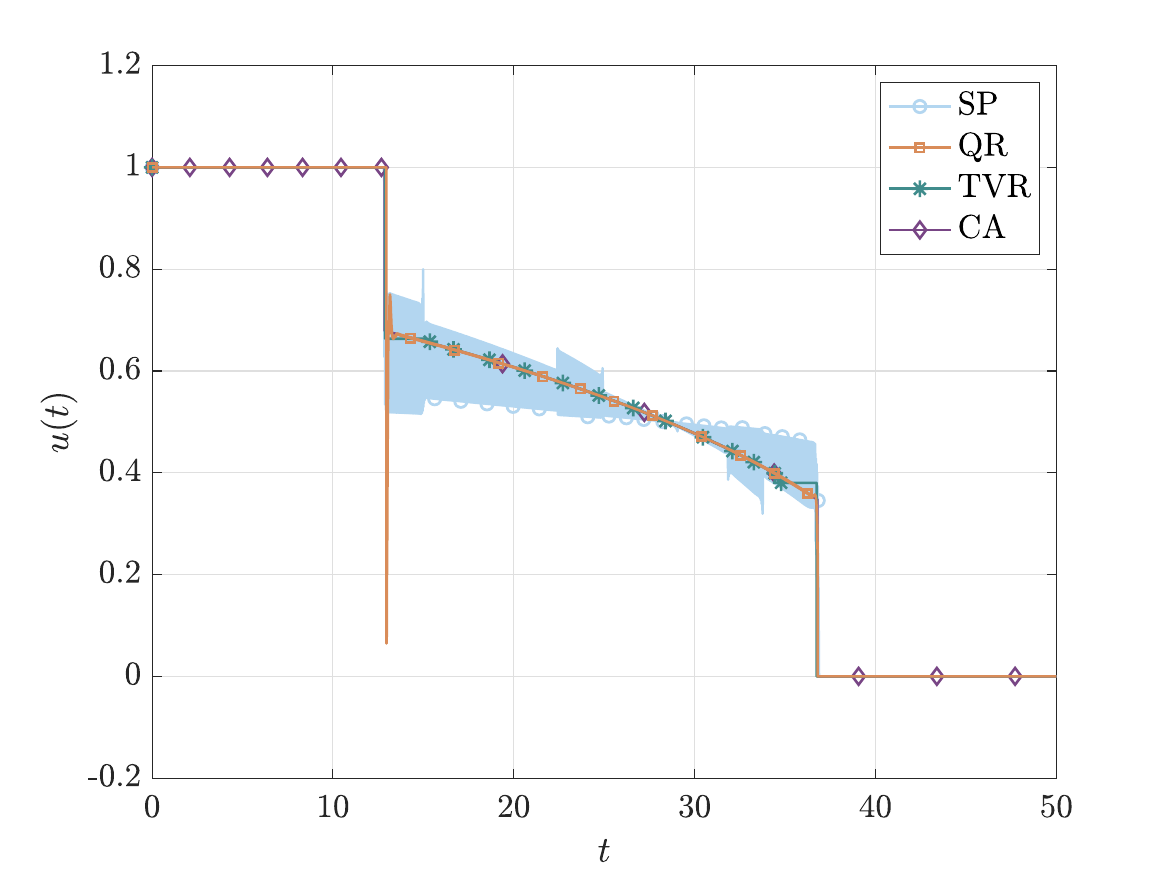}
         \caption{Optimized control, $u$.}
         \label{fig:u_SIR}
     \end{subfigure}
     \hfill
     \begin{subfigure}{0.49\textwidth}
         \centering
         \includegraphics[width=\textwidth]{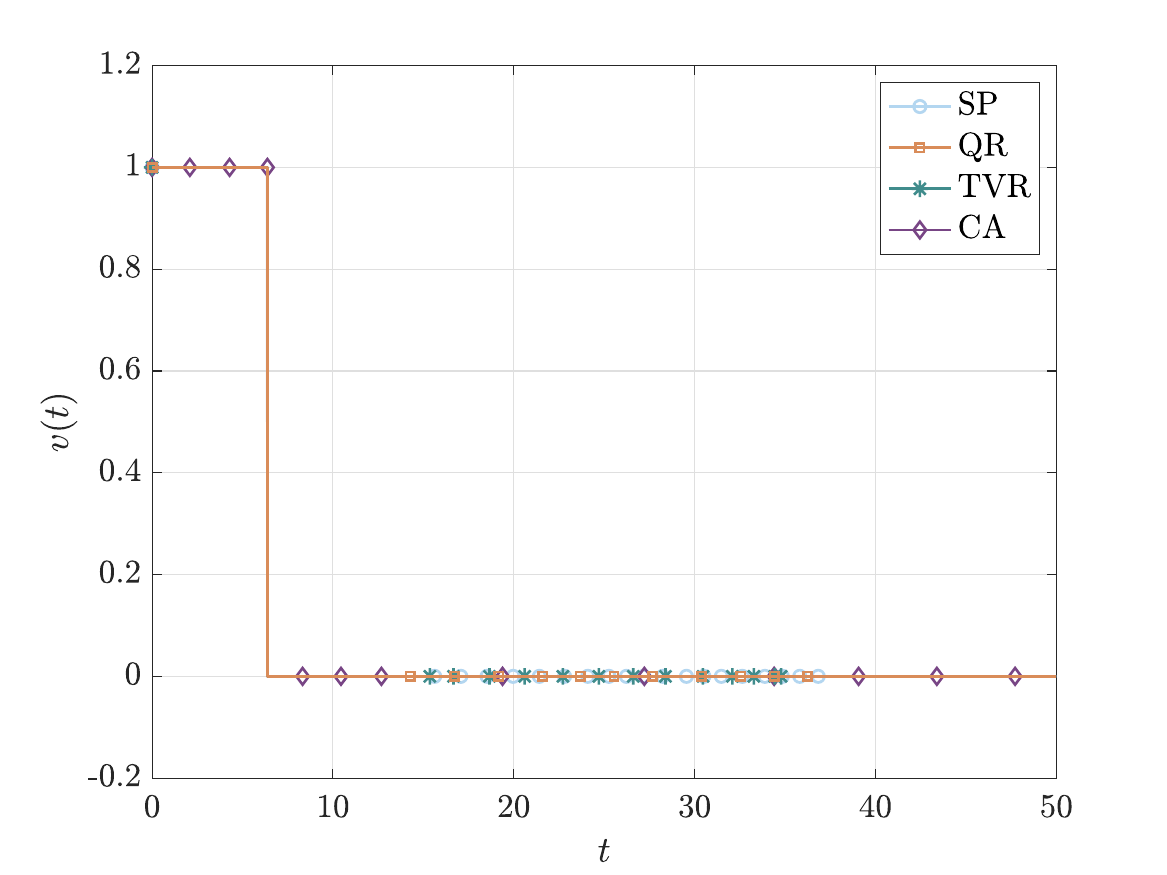}
         \caption{Optimized control, $v$.}
         \label{fig:v_SIR}
     \end{subfigure}
     \caption{Control for Example 2 using the SP, QR ($\epsilon=10^{-1}$), TVR ($\epsilon = 3 \times 10^{-2}$), and CA methods.}
     \label{fig:controls_SIR}
\end{figure}

\begin{figure}[htbp]
     \centering
     \begin{subfigure}{0.49\textwidth}
         \centering
         \includegraphics[width=\textwidth]{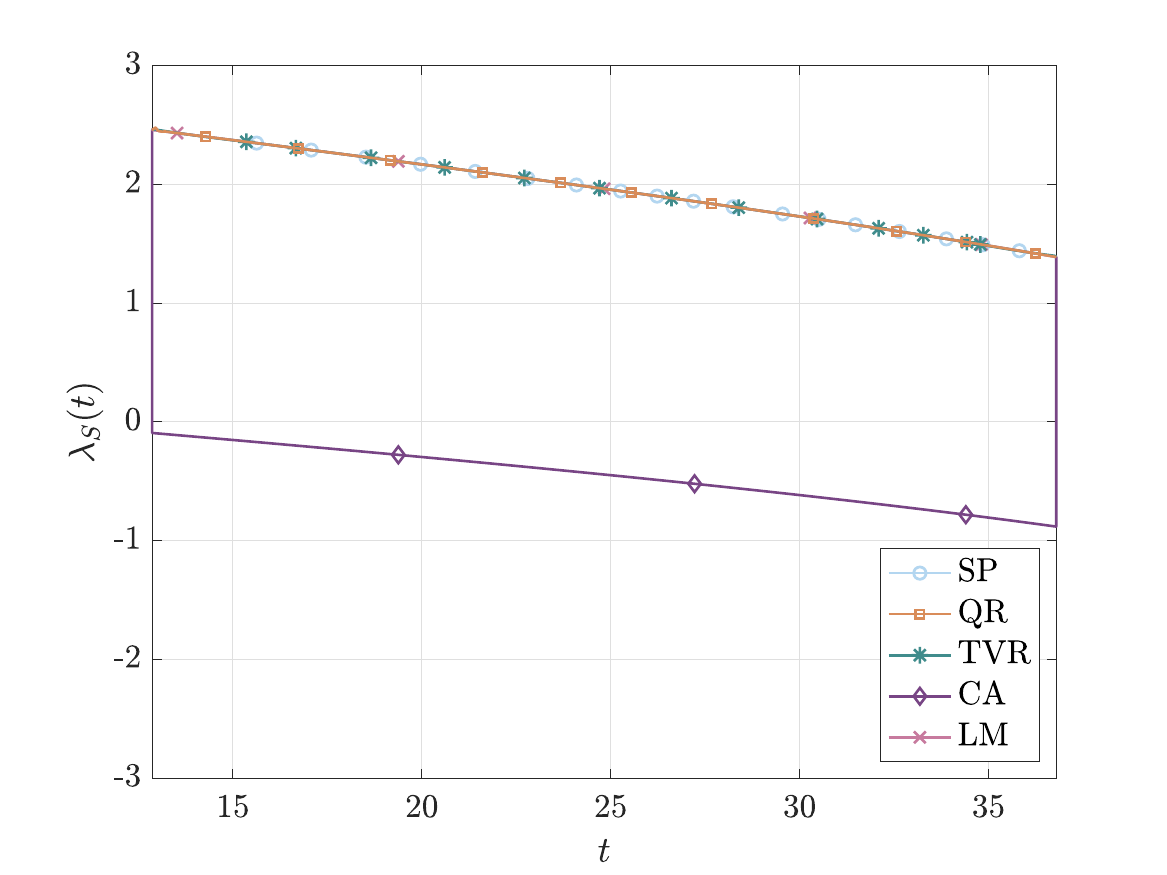}
         \caption{Optimized costate, $\lambda_S$.}
         \label{fig:coS_SIR}
     \end{subfigure}
     \hfill
     \begin{subfigure}{0.49\textwidth}
         \centering
         \includegraphics[width=\textwidth]{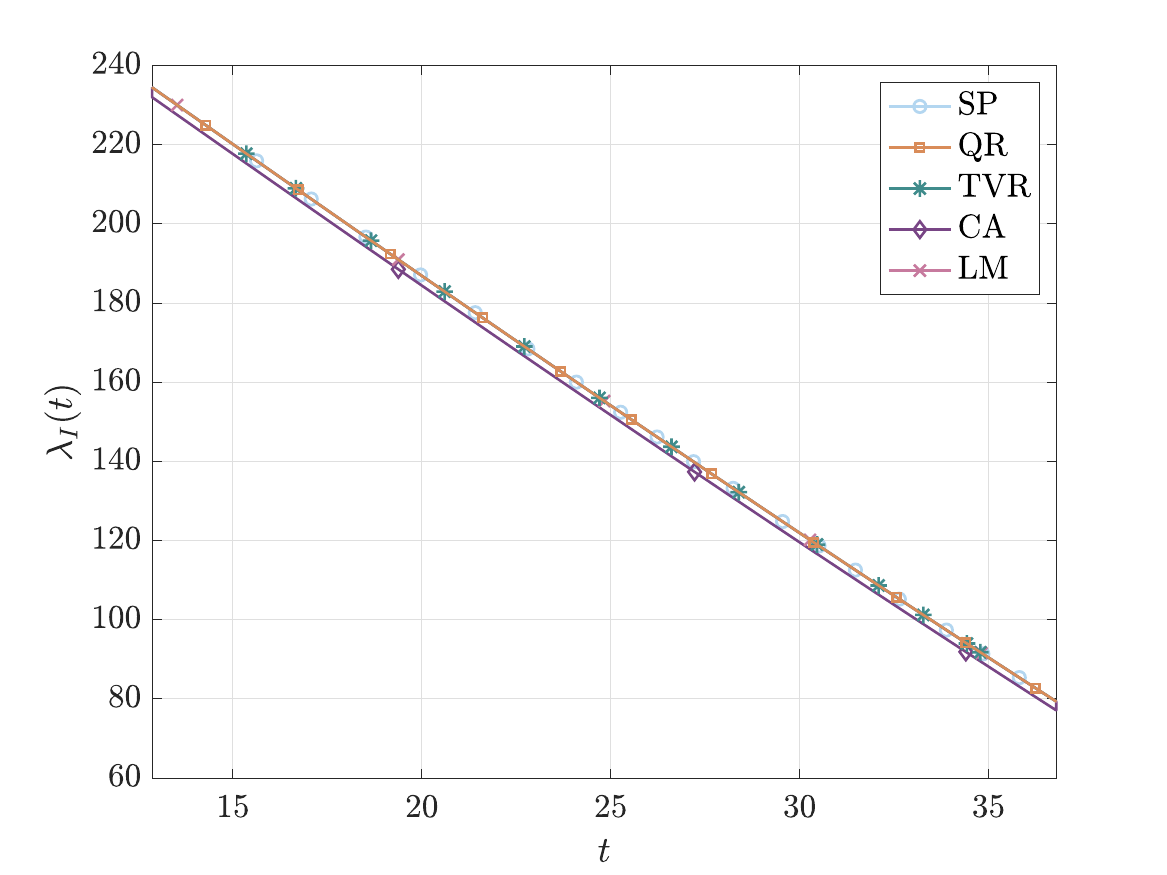}
         \caption{Optimized costate, $\lambda_I$.}
         \label{fig:coI_SIR}
     \end{subfigure}
     \hfill
     \begin{subfigure}{0.49\textwidth}
         \centering
         \includegraphics[width=\textwidth]{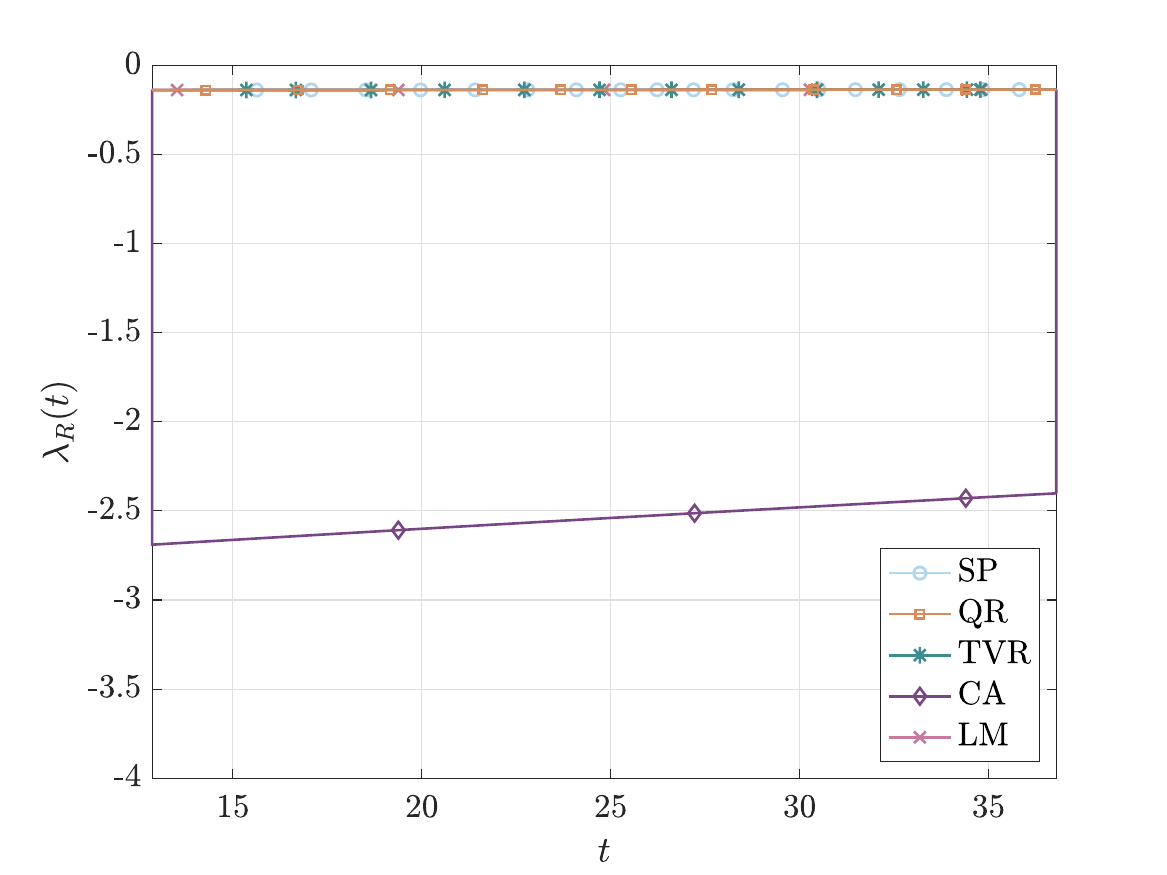}
         \caption{Optimized costate, $\lambda_R$.}
         \label{fig:coR_SIR}
     \end{subfigure}
     \caption{Comparison of the SP, QR ($\epsilon = 10^{-1}$), TVR ($\epsilon = 3 \times 10^{-2}$), CA, and LM costate approximations in the singular phase for Example 2.}
     \label{fig:costates_SIR}
\end{figure}

\begin{figure}[htbp]
     \centering
     \begin{subfigure}{0.49\textwidth}
         \centering
         \includegraphics[width=\textwidth]{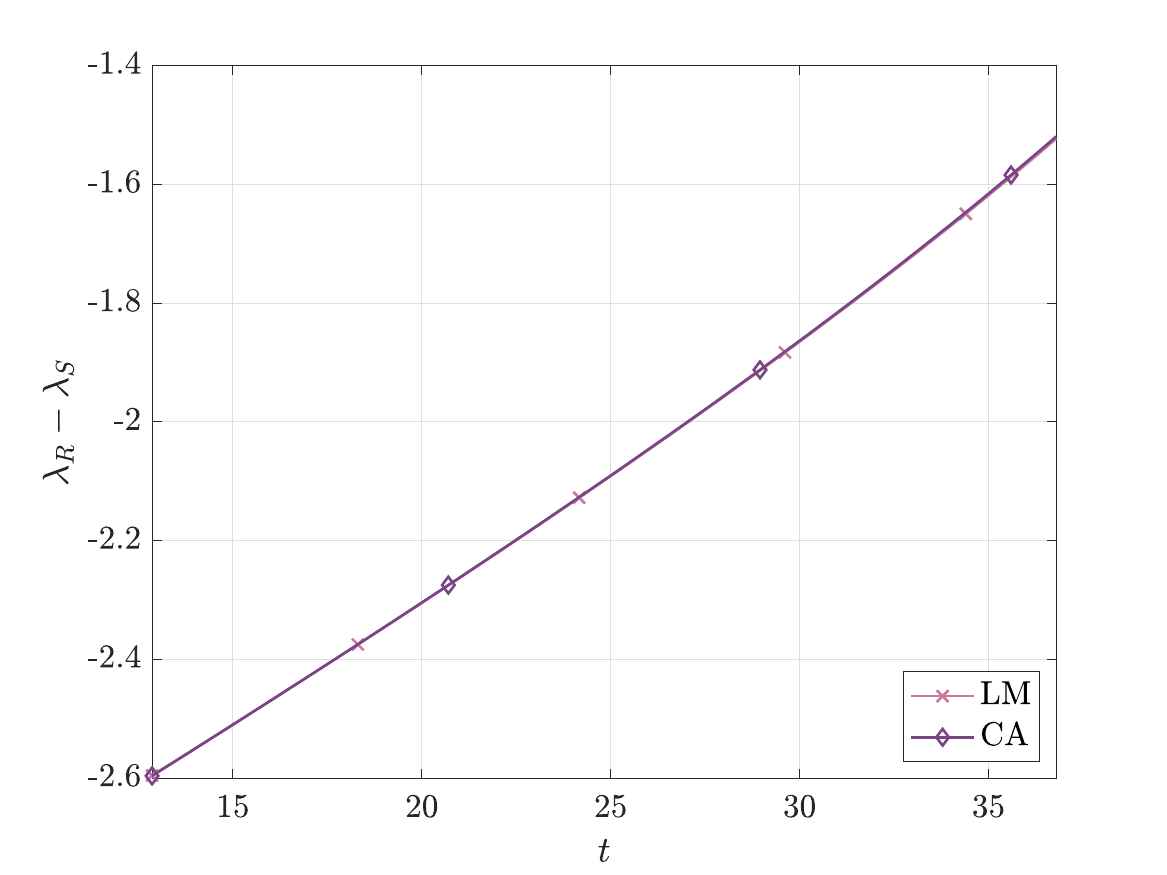}
         \caption{$\lambda_R-\lambda_S$ using the LM and CA costates.}
         \label{fig:deltRS_SIR}
     \end{subfigure}
     \hfill
     \begin{subfigure}{0.49\textwidth}
         \centering
         \includegraphics[width=\textwidth]{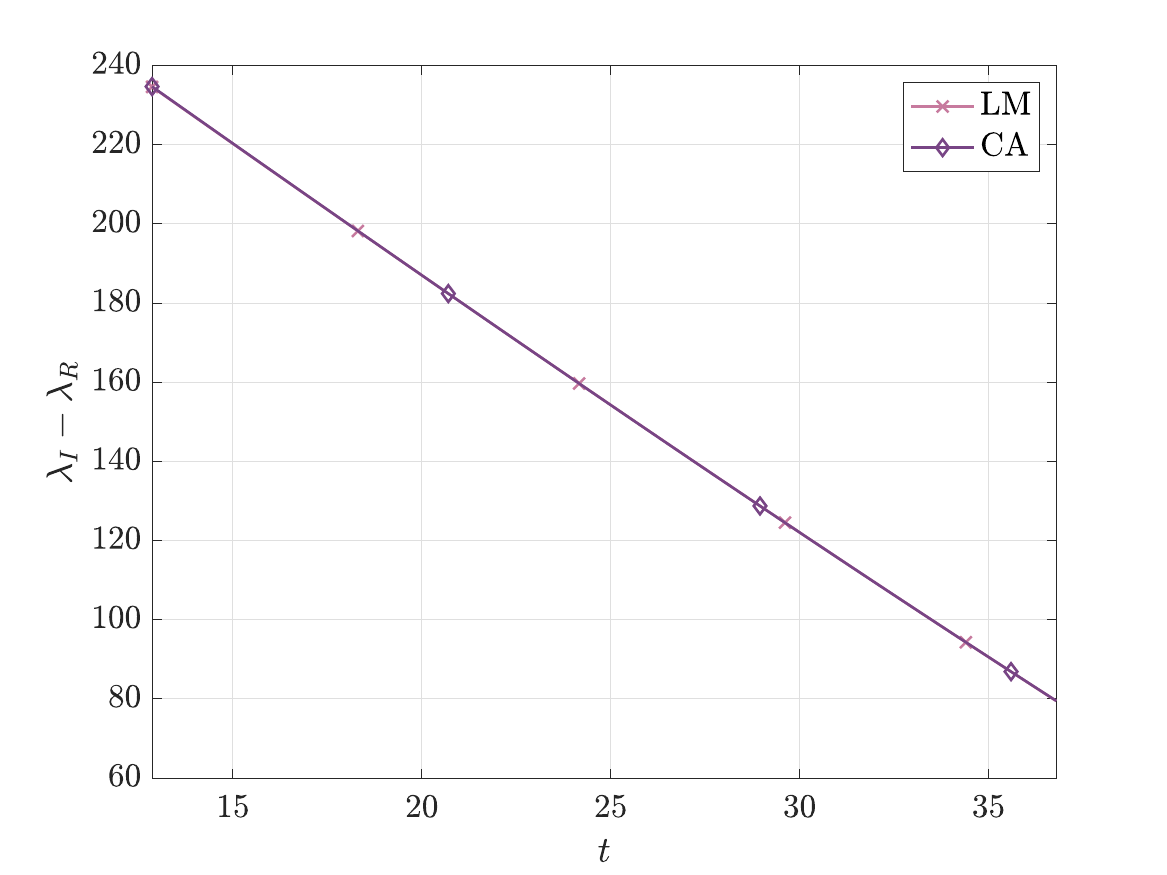}
         \caption{$\lambda_I-\lambda_R$ using the LM and CA costates.}
         \label{fig:deltIR_SIR}
     \end{subfigure}
     \hfill
     \begin{subfigure}{0.49\textwidth}
         \centering
         \includegraphics[width=\textwidth]{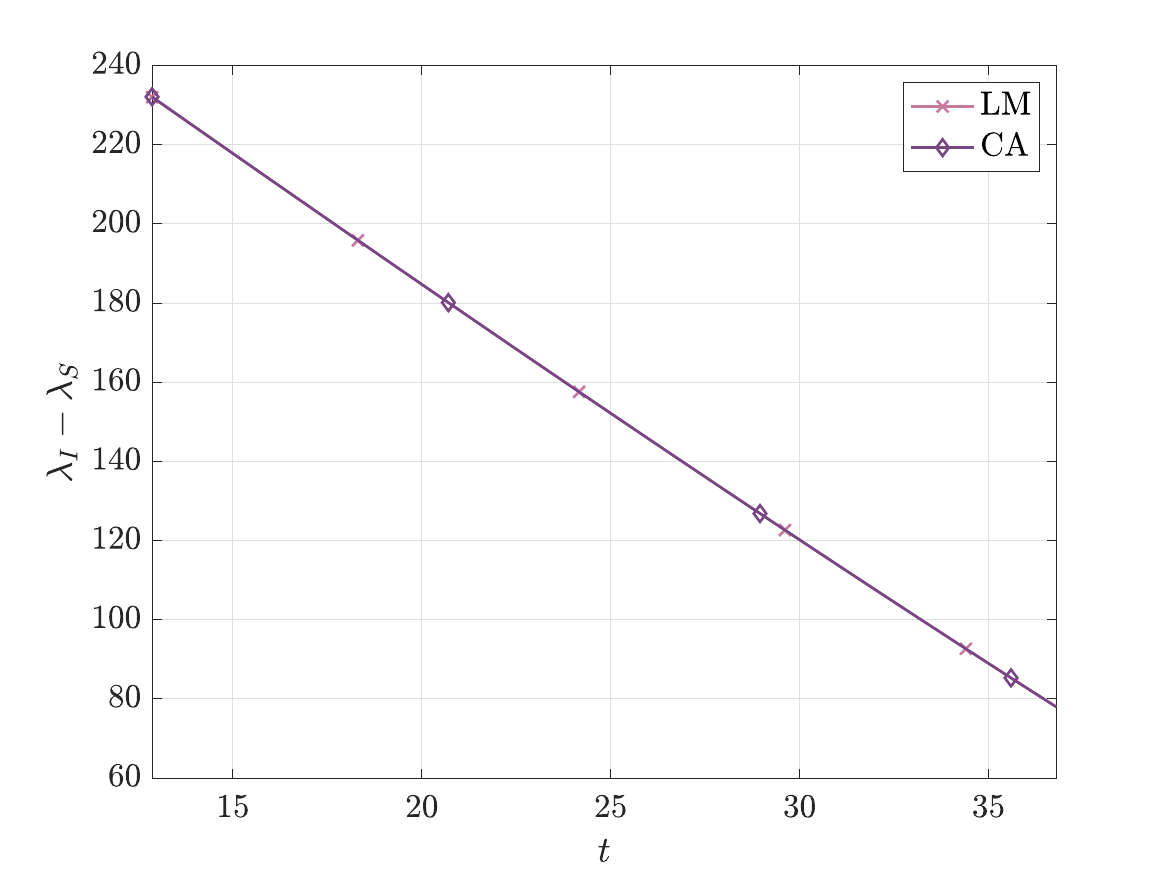}
         \caption{$\lambda_I-\lambda_S$ using the LM and CA costates.}
         \label{fig:deltIS_SIR}
     \end{subfigure}
     \caption{Comparison of costate differences in the singular phase obtained using the CA and LM costate approximations for Example 2.}
     \label{fig:delta_SIR}
\end{figure}

\begin{figure}[htbp]
     \centering
     \begin{subfigure}{0.49\textwidth}
         \centering
         \includegraphics[width=\textwidth]{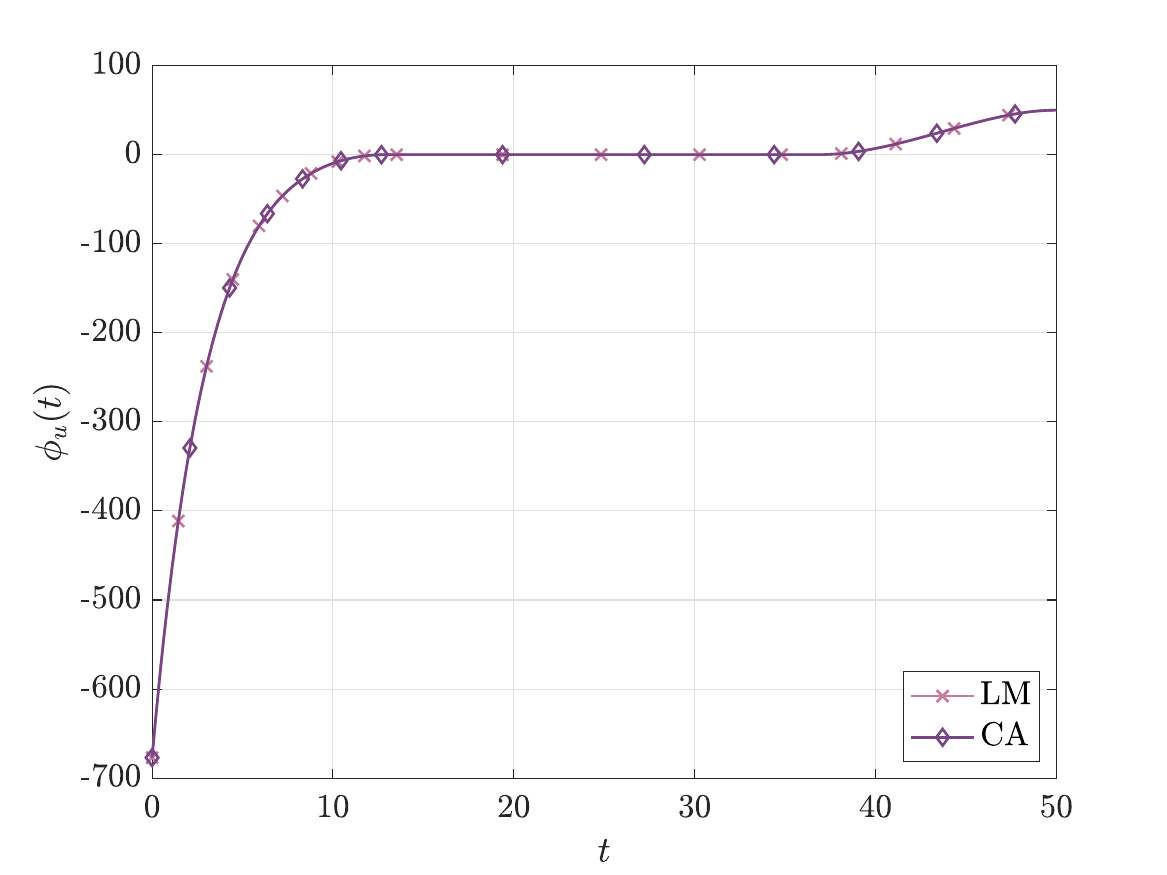}
         \caption{$\phi_u$ for entire time horizon.}
         \label{fig:phi_SIR}
     \end{subfigure}
     \hfill
     \begin{subfigure}{0.49\textwidth}
         \centering
         \includegraphics[width=\textwidth]{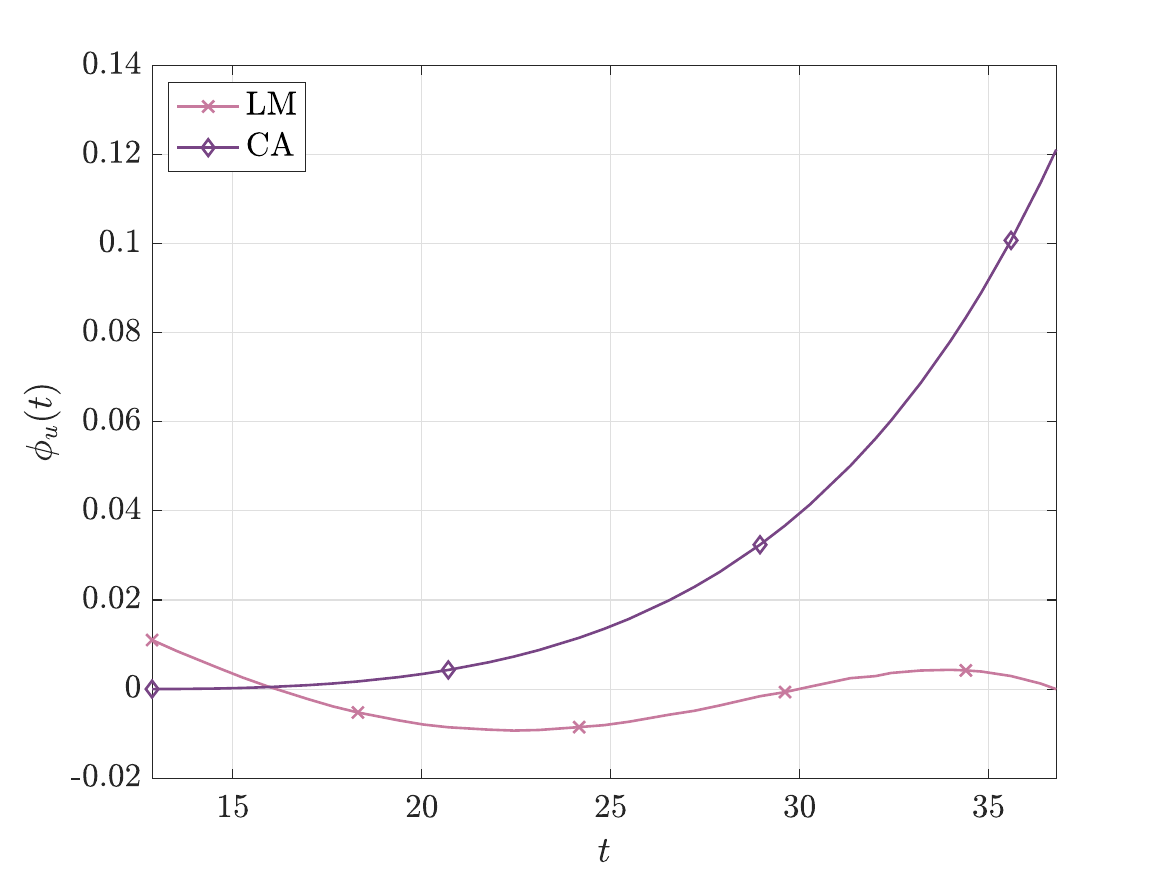}
         \caption{$\phi_u$ in the singular phase.}
         \label{fig:phi_P3_SIR}
     \end{subfigure}
     \hfill
     \begin{subfigure}{0.49\textwidth}
         \centering
         \includegraphics[width=\textwidth]{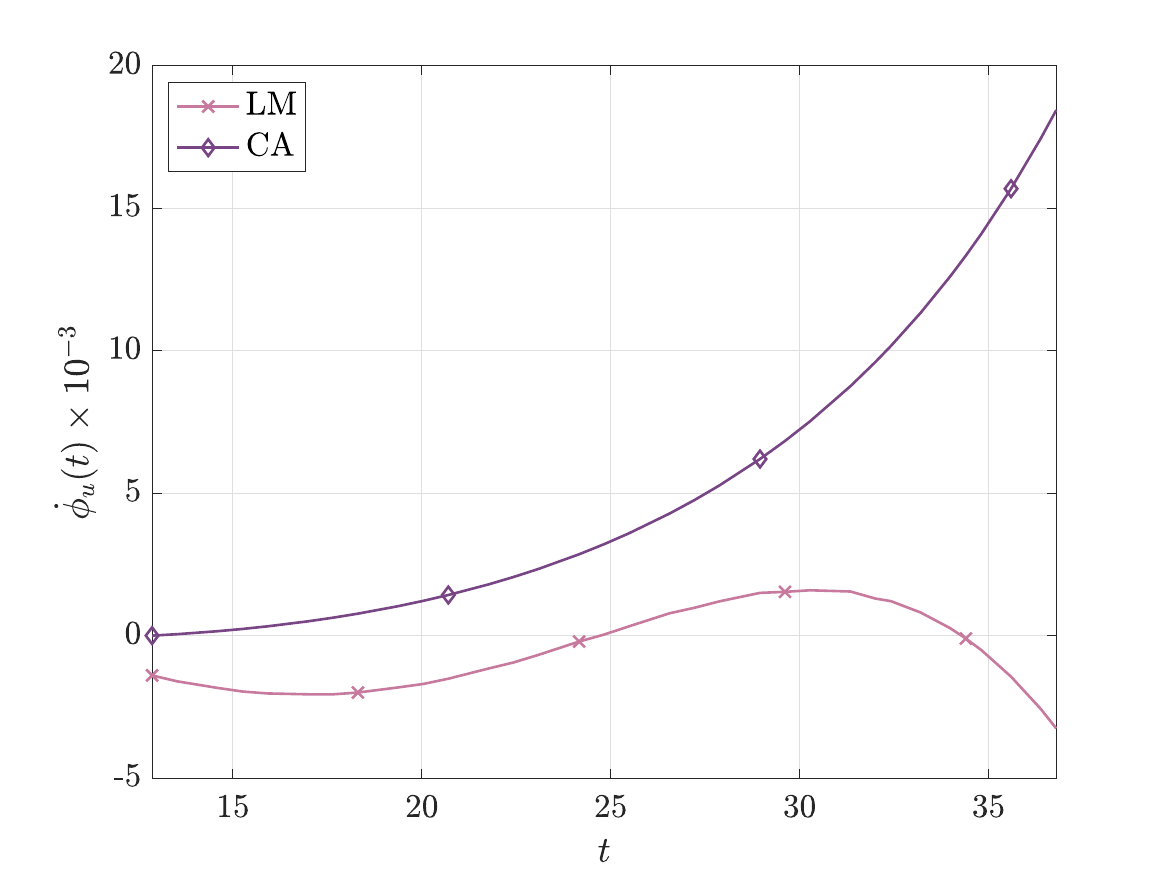}
         \caption{$\dot{\phi}_u$ in the singular phase.}
         \label{fig:phidot_P3_SIR}
     \end{subfigure}
     \hfill
     \begin{subfigure}{0.49\textwidth}
         \centering
         \includegraphics[width=\textwidth]{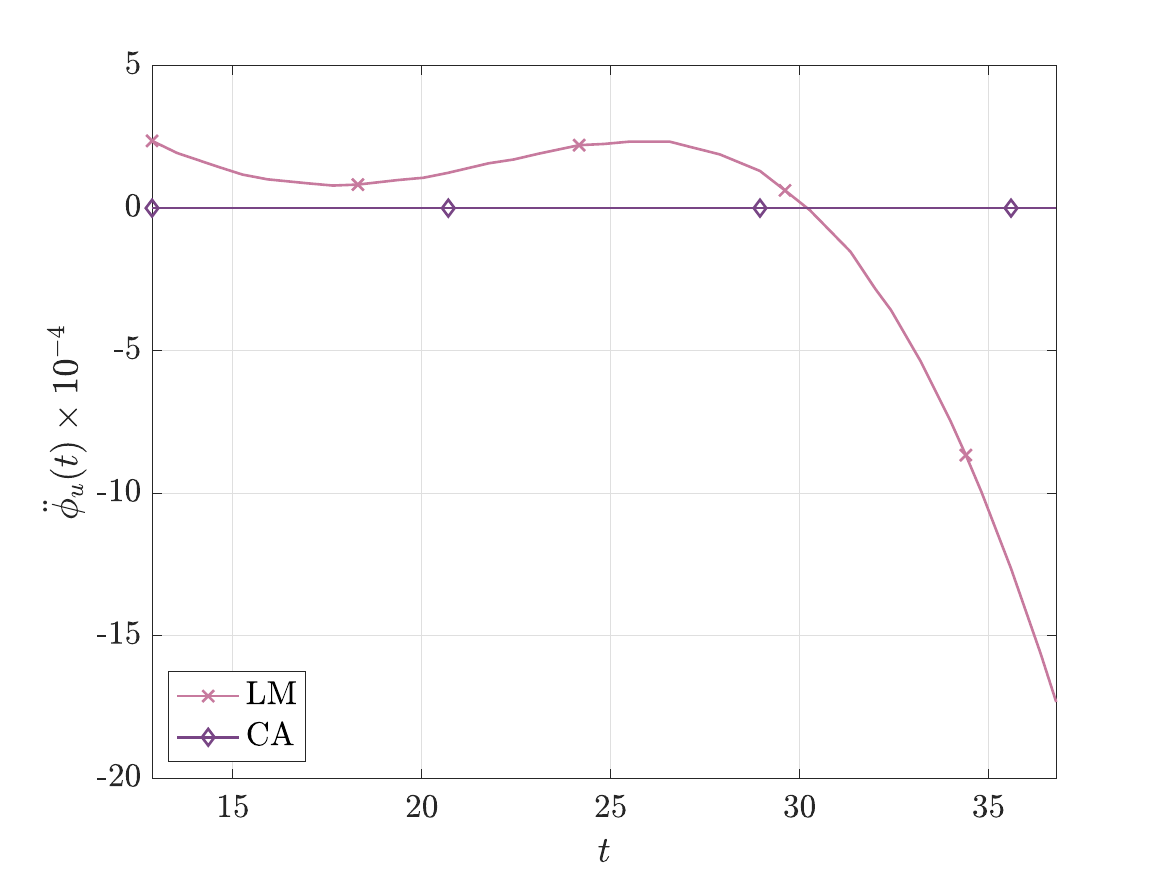}
         \caption{$\ddot{\phi}_u$ in the singular phase.}
         \label{fig:phiddot_SIR}
     \end{subfigure}
     \caption{Switching function, $\phi_u$, and its first two time derivatives, $\dot{\phi}_u$ and $\ddot{\phi}_u$, for Example 2 using the CA and LM costate approximations.}
     \label{fig:switchFun_SIR}
\end{figure}

The control and costate obtained using the four methods are shown in Figs.~\ref{fig:controls_SIR} and \ref{fig:costates_SIR}, respectively, while  Fig.~\ref{fig:delta_SIR} provides a comparison of the differences between the costates as they appear in the switching function and its derivatives and higher-order singular arc conditions. 
Figure~\ref{fig:switchFun_SIR} shows the switching function and its derivatives in the singular phase. The solutions for each method are then compared in Table~\ref{tab:sirComp}.

\renewcommand{\arraystretch}{1.3}
\begin{table}[htbp]
    \centering
    \normalsize
    \caption{Comparison of computational results for Example 2.}
    \begin{tabular}{|c|c|c|c|c|c|c|c|}
    \hline \hline
    & $t_s^{\{1\}}$ & $t_s^{\{2\}}$ & $t_s^{\{3\}}$ &$\mathcal{J}^*$ & $\epsilon$ & $\delta$ & $\eta$ \\
    \hline \hline
    SP & - & - & - & $6579.6882$ & - & - & - \\
    \hline \hline
    QR & $6.3766$ & $12.9569$ & $36.8033$ & $6579.6884$ & $10^{-1}$ & $8.609\times10^{-6}$ & - \\
    \hline
    QR & $6.3765$ & $12.9975$ & $36.8017$ & $6579.6887$ & $5\times10^{-2}$ & $7.097\times10^{-6}$ & - \\
    \hline
    QR & $6.3766$ & $12.9396$ & $36.8162$ & $6579.6883$ & $10^{-2}$ & $8.598\times10^{-6}$ & - \\
    \hline \hline
    TVR & $6.3767$ & $12.9118$ & $36.7076$ & $6579.7161$ & $10^{-1}$ & - &  $2.659\times10^{-2}$ \\
    \hline
    TVR & $6.3766$ & $12.8964$ & $36.7330$ & $6579.7026$ & $5 \times10^{-2}$ & - & $1.383\times10^{-2}$ \\
    \hline
    TVR & $6.3766$ & $12.8884$ & $36.7471$ & $6579.6970$ & $3 \times 10^{-2}$ & - & $8.498\times10^{-3}$ \\
    \hline \hline
    CA & $6.3766$ & $12.8620$ & $36.7943$ & $6579.6882$ & - & - & - \\
    \hline
    \hline
    \end{tabular}
    \label{tab:sirComp}
\end{table}


The challenge with this example is that the singular control $u$ depends upon both the state and costate, and the singular arc occurs in an interval where the control $v$ is bang-bang.  First, Fig.~\ref{fig:u_SIR} shows that the control $u$ obtained using the SP method is highly oscillatory in the singular region while a reasonably accurate solution is obtained for the bang-bang control $v$. Second, the QR control exhibits a pronounced dip near the beginning of the singular phase. Third, the TVR control $u$ behaves similarly to the control $u$ obtained using either the QR or CA methods, although the control obtained using the TVR method is slightly smaller near the start of the singular phase and slightly larger near the end of the singular phase.  

In contrast to the three other methods, the singular control $u$ obtained using the CA method is smooth in the singular phase.  In addition, it is seen from Table~\ref{tab:sirComp} that, depending upon the value of $\epsilon$, the second and third switch times $t_s^{\{2\}}$ and $t_s^{\{3\}}$ obtained using either the QR or TVR method differ significantly from these same switch times obtained using the CA method.  Furthermore, the third switch time and objective value obtained using the QR method are in close agreement with these same quantities obtained using the CA method. Finally, Fig.~\ref{fig:v_SIR} shows that the bang-bang control $v$ is in close agreement using all four methods. 

Next, the three components of the costate in the singular phase are shown in Fig.~\ref{fig:costates_SIR}, where it is seen that the CA costate differs from the LM costate \cite{AbadiaDoyleRao2026}.  While the individual components of the CA and LM costates differ, it is noted that both singular arc entrance conditions depend upon only differences between costate components, and it is seen in  
Fig.~\ref{fig:delta_SIR} that these differences are in close agreement. Furthermore, Fig.~\ref{fig:switchFun_SIR} shows $\phi_u$, $\dot{\phi}_u$, and $\ddot{\phi}_u$ where it is seen that these three functions have similar orders of magnitude but the function values obtained using the CA costate are closer to zero compared with the function values obtained using the LM costate.  These results suggest that the singular arc conditions are approximately satisfied using either the CA or LM costate approximations and that the individual costate components may not be uniquely determined by the singular arc conditions alone.

\clearpage

\subsection{Example 3: Jacobson's Problem} \label{ex: jacobson}
\begin{figure}[htbp]
    \centering
    \includegraphics[width=0.49\linewidth]{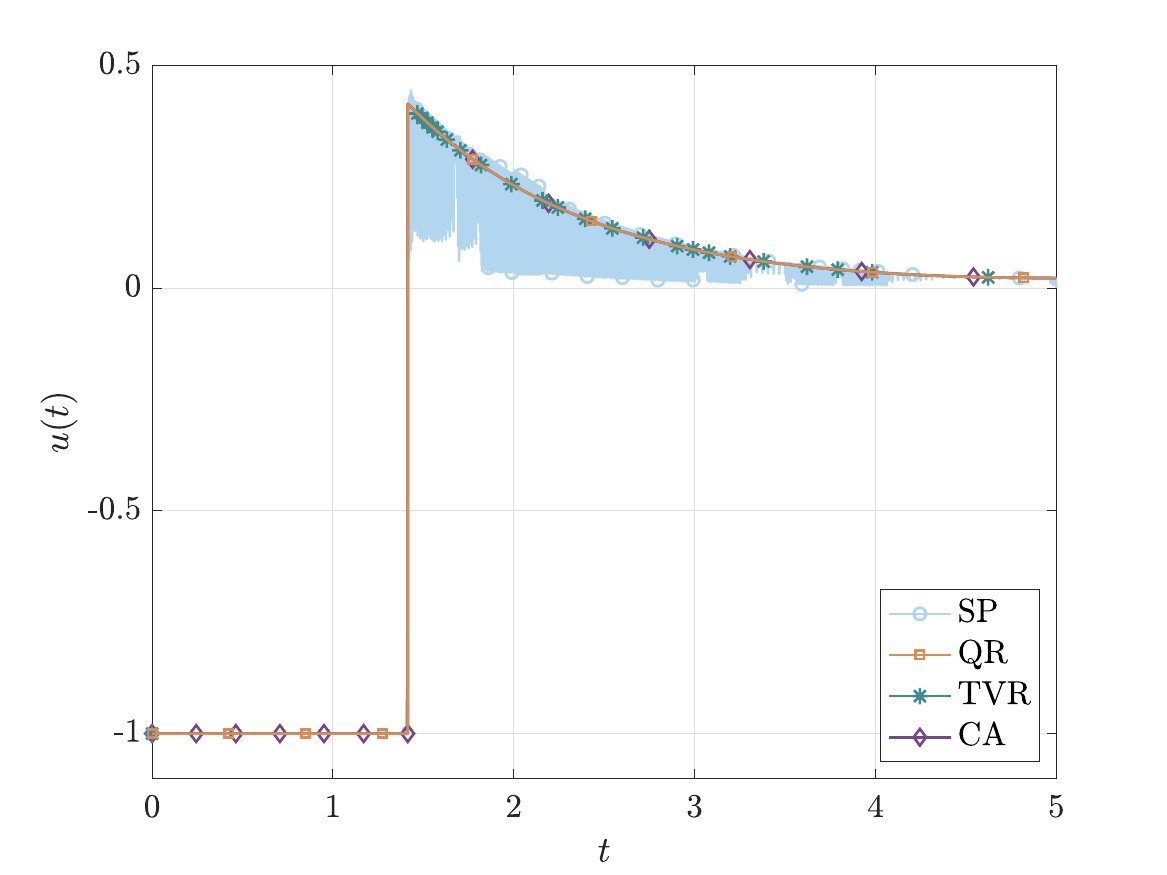}
    \caption{Control for Example 3 using the SP, QR ($\epsilon = 10^{-5}$), TVR ($\epsilon = 10^{-8}$), and CA methods.}
    \label{fig:u_jacobson}
\end{figure}

\begin{figure}[ht]
     \centering
     \begin{subfigure}{0.49\textwidth}
         \centering
         \includegraphics[width=\textwidth]{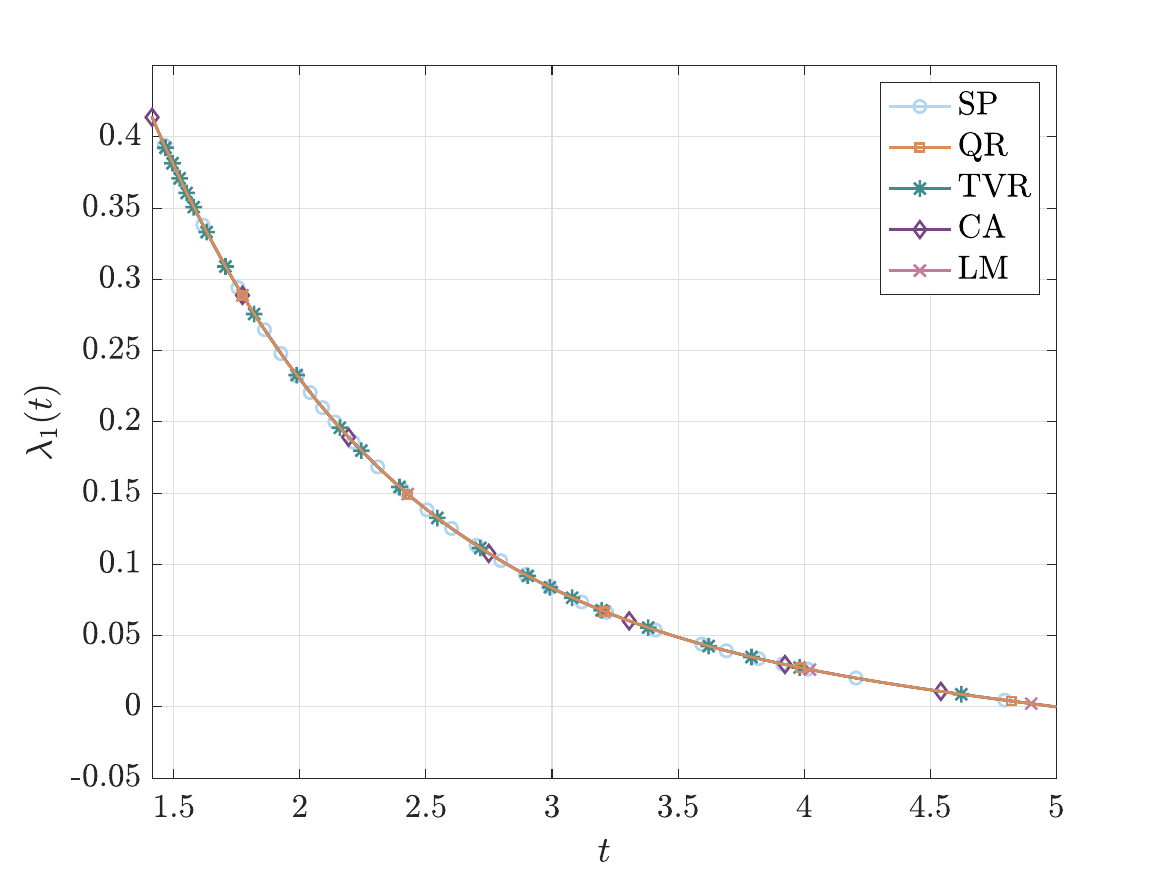}
         \caption{Optimized costate, $\lambda_1$.}
         \label{fig:co1_jacobson}
     \end{subfigure}
     \hfill
     \begin{subfigure}{0.49\textwidth}
         \centering
         \includegraphics[width=\textwidth]{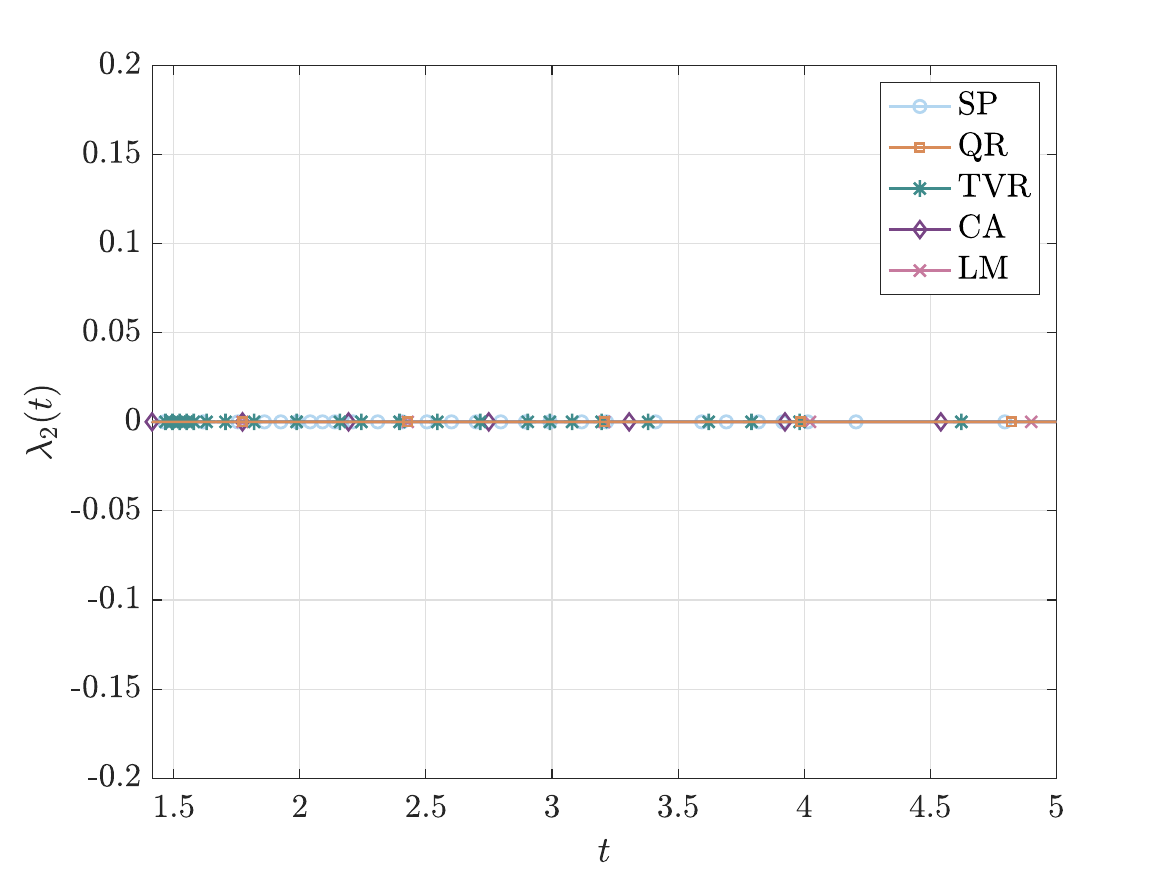}
         \caption{Optimized costate, $\lambda_2$.}
         \label{fig:co2_jacobson}
     \end{subfigure}
     \caption{Comparison of the SP, QR ($\epsilon = 10^{-5}$), TVR ($\epsilon = 10^{-8}$), CA, and LM costate approximations in the singular phase for Example 3.}
     \label{fig:costates_jacobson}
\end{figure}

Consider the following optimal control problem \cite{PagerRao2022, Jacobson1970}: minimize 
\begin{equation}
    \mathcal{J} = \frac{1}{2}\int_0^{t_f}(x_1^2(t) + x_2^2(t))\mathrm{d}t,
\end{equation}
subject to the dynamic constraints
\begin{equation}
    \begin{aligned}
        \dot{x}_1(t) &= x_2(t),\\
        \dot{x}_2(t) &= u(t),
    \end{aligned}
\end{equation}
the control constraint
\begin{equation}
    -1 \leq u(t) \leq 1,
\end{equation}
and boundary conditions
\begin{equation}
    \begin{aligned}
        x_1(0) &= 0, & x_1(t_f) &= \text{Free},\\
        x_2(0) &= 1, & x_2(t_f) &= \text{Free},\\
    \end{aligned}
\end{equation}
where $t_f = 5$. In Ref.~\cite{Aghaee2021}, the analytic switch time is found to be $t_s^{\{1\}} = 1.41376409$, which is used for comparison in Table~\ref{tab:jacobsonComp}. Jacobson's problem has a bang-singular control structure with a first-order singular arc. For compactness, explicit time dependence is suppressed in the following derivation. The switching function can be calculated as
\begin{equation}
    \phi = \lambda_2.
\end{equation}
Differentiating the switching function with respect to time yields
\begin{equation}
    \begin{aligned}
        \dot{\phi} &= -x_2 - \lambda_1,\\
        \ddot{\phi} &= -u+x_1.
    \end{aligned}
\end{equation}
Setting the second derivative of the switching function equal to zero yields the singular control $u = x_1$. The control first appears in the second derivative of the switching function, indicating a first-order singular arc with a singular control that depends only on the state. However, the switching function and its first derivative are dependent on the costate variables. Therefore, the costate dynamics must be included in the singular phase when applying the CA method to enforce the entrance conditions. The costate dynamics for this problem can be written as follows:
\begin{equation}
    \begin{aligned}
        \dot{\lambda}_1 &= -x_1,\\
        \dot{\lambda}_2 &= -x_2 - \lambda_1.
    \end{aligned}
\end{equation}
For the CA method, the state dynamics are augmented with the costate dynamics in the singular phase. The entrance conditions $\phi(t_s^{\{1\}}) = 0$ and $\dot{\phi} (t_s^{\{1\}}) = 0$ are enforced, while the path constraint \(\ddot{\phi}= 0\) is imposed throughout the singular phase. For the QR method, the stopping tolerance for the quadratic regularization term is $\delta_\mathrm{tol} = 10^{-14}$. The control and costate obtained using the four methods are shown in Figs.~\ref{fig:u_jacobson} and \ref{fig:costates_jacobson}, respectively, and the results are compared in Table~\ref{tab:jacobsonComp}.

\renewcommand{\arraystretch}{1.3}
\begin{table}[ht!]
    \centering
    \normalsize
    \caption{Comparison of computational results for Example 3.}
    \begin{tabular}{|c|c|c|c|c|c|}
    \hline \hline
    & $t_s^{\{1\}}$ & $\mathcal{J}^*$ & $\epsilon$ & $\delta$ & $\eta$ \\
    \hline \hline
    SP & - & $0.3771$ & - & - & - \\
    \hline \hline
    QR & $1.4074$ & $0.3770$ & $10^{-2}$ & $1.110\times10^{-7}$ & - \\
    \hline
    QR & $1.4114$ & $0.3770$ & $10^{-3}$ & $7.341\times10^{-9}$ & - \\
    \hline
    QR & $1.4129$ & $0.3770$ & $10^{-4}$ & $8.366\times10^{-13}$ & - \\
    \hline
    QR & $1.4138$ & $0.3770$ & $10^{-5}$ & $3.220\times10^{-14}$ & - \\
    \hline \hline
    TVR & $1.4119$ & $0.3770$ & $10^{-5}$ & - & $3.689\times10^{-6}$ \\
    \hline
    TVR & $1.4135$ & $0.3770$ & $10^{-6}$ & - & $6.696\times10^{-6}$ \\
    \hline
    TVR & $1.4136$ & $0.3770$ & $10^{-7}$ & - & $5.610\times10^{-7}$ \\
    \hline
    TVR & $1.4137$ & $0.3770$ & $10^{-8}$ & - & $1.053\times10^{-7}$ \\
    \hline \hline
    CA & $1.4138$ & $0.3770$ & - & - & - \\
    \hline \hline
    Ref.~\cite{PagerRao2022} 
    & $1.4138$ & $0.3770$ & $10^{-8}$ & $6.31\times10^{-14}$ & - \\
    \hline
    Ref.~\cite{Aghaee2021} & $1.4138$ & - & - & - & -\\
    \hline \hline
    \end{tabular}
    \label{tab:jacobsonComp}
\end{table}

Example 3 presents an interesting case in which the singular control depends only on the state, while the singular arc entrance conditions depend on the costate variables. Similar to the previous examples, the SP control is highly oscillatory in the singular region but captures the bang control structure accurately (Fig.~\ref{fig:u_jacobson}). The QR, TVR, and CA methods produce closely agreeing controls. As shown in Table~\ref{tab:jacobsonComp}, for the smallest values of $\epsilon$ considered, the QR and CA methods produce switch times that agree more closely with the analytic switch time than the TVR method. For both QR and TVR, the computed switch times approach the analytic switch time reported in Ref.~\cite{Aghaee2021} as $\epsilon$ decreases. Additionally, QR, TVR, and CA all produce nearly identical objective values for this example. Overall, this example demonstrates that even when the singular control depends only on the state, costate augmentation can be used to enforce costate-dependent singular arc entrance conditions.

\section{Summary of Numerical Results}\label{sec:summary-of-results}

The three examples demonstrate various aspects of the CA method developed in this paper.  The first example has a singular-bang control structure, where the singular arc conditions depend explicitly upon the costate but an analytic expression for the optimal control is available.  In addition, this first example shows that the CA method is effective without requiring algebraic manipulation and simplification even if the costate could have been eliminated via such simplifications.  The second example demonstrates that the CA method is effective for a problem where one of the control components is singular while another control component is bang-bang. Finally, the third example demonstrates that the CA method can also be applied when the singular control depends upon only the state while the singular arc entrance conditions depend upon the costate. 


\section{Conclusions} \label{sec:conclusions}
A direct collocation method has been presented for solving singular optimal control problems in which the singular control and/or singular arc entrance conditions depend upon the costate. Given an a priori control structure, the optimal control problem is partitioned into regular, bang-bang, and singular phases. In singular phases, the singular arc entrance conditions are enforced explicitly, the appropriate higher-order derivative of the switching function is enforced as a path constraint, and the singular control is retained as an optimization variable. Furthermore, the costate dynamics are augmented to the state dynamics only in singular phases where the singular control and/or singular arc entrance conditions depend upon the costate. Consequently, the method does not require either algebraic simplification of the singular arc conditions or solution of the potentially unstable Hamiltonian dynamics over the entire problem horizon. It is shown that, under appropriate assumptions, the costate-augmented formulation preserves global optimality of the original optimal control problem.  The resulting multiple-phase optimal control problem is solved using an integral Legendre-Gauss-Lobatto collocation method. The method of this paper has been compared against a single-phase formulation and two regularization methods for solving singular optimal control problems. Unlike the regularization methods considered, the CA method explicitly enforces the singular arc conditions, including those that depend on the costate, without introducing regularization terms. The numerical results demonstrate that the CA method accurately approximates both the singular control and the locations of the discontinuities in the control without requiring regularization. 


\section*{Acknowledgments}
The authors gratefully acknowledge support for this research from the NASA Florida Space Grant Consortium under grant 80NSSC25M7086 and from APQX LLC under contract AGR00036372.

\section*{Declaration of AI Use}

During the preparation of this manuscript, the authors used ChatGPT (GPT-6.2, OpenAI) to assist in formulating Proposition~1, developing and checking its proof, and improving the clarity of the manuscript. All mathematical derivations and logical arguments were independently verified and refined by the authors, who take full responsibility for the mathematical rigor, accuracy, and content of the manuscript.

\section*{Declaration of Conflict of Interest}
Anil V.~Rao serves as a paid consultant to APQX, and APQX licenses the software $\mathbb{GPOPS-II}$ used in this research.

\singlespacing
\normalsize\normalfont
\bibliographystyle{aiaa-custom}

\end{document}